\documentclass[reqno,12pt]{amsart}
\usepackage[margin=1in,marginparwidth=.85in]{geometry}
\usepackage[dvipsnames]{xcolor}
\usepackage{enumitem}
\usepackage{cite}
\usepackage{comment}
\usepackage{float}
\usepackage{tikz}
\usetikzlibrary{calc}
\usepackage{graphicx}
\usepackage{amssymb}
\usepackage{bbm}
\usepackage[
	colorlinks,
	linkcolor={black},
	citecolor={black},
	urlcolor={black}
]{hyperref}

\newif\ifshownotes
\shownotestrue
\ifshownotes
  \usepackage{todonotes}
\else
  \usepackage[disable]{todonotes}
\fi

\newcommand{\bbC}{{\mathbb{C}}}
\newcommand{\bbN}{{\mathbb{N}}}
\newcommand{\bbR}{{\mathbb{R}}}
\newcommand{\bbS}{{\mathbb{S}}}
\newcommand{\bbT}{{\mathbb{T}}}
\newcommand{\bbZ}{{\mathbb{Z}}}
\newcommand{\bb}{{\mathfrak{b}}}

\newcommand{\cE}{{\mathcal{E}}}
\newcommand{\cG}{{\mathcal{G}}}

\newcommand{\cL}{{\mathcal{L}}}
\newcommand{\cM}{{\mathcal{M}}}
\newcommand{\cP}{{\mathcal{P}}}
\newcommand{\cT}{{\mathcal{T}}}
\newcommand{\cU}{{\mathcal{U}}}
\newcommand{\cV}{{\mathcal{V}}}
\newcommand{\cW}{{\mathcal{W}}}
\newcommand{\cK}{{\mathcal{K}}}

\newcommand{\rmd}{{\mathrm{d}}}

\newcommand{\sfS}{{\mathsf{S}}}
\DeclareMathOperator{\Ran}{Ran}

\newtheorem{theorem}{Theorem}[section]
\newtheorem{prop}[theorem]{Proposition}
\newtheorem{corollary}[theorem]{Corollary}
\newtheorem{lemma}[theorem]{Lemma}
\theoremstyle{definition}

\newtheorem{remarkinner}[theorem]{Remark}
\newenvironment{remark}
  {%
    \pushQED{\qed}%
    \remarkinner
  }
  {%
    \popQED
    \endremarkinner
  }
\newtheorem{example}[theorem]{Example}
\numberwithin{equation}{section}

\def\set#1{\left\{#1\right\}}
\newcommand{\Duistermaat}{{\iota}}
\newcommand{\Hermitian}{\operatorname{Herm}}
\newcommand{\symplectic}{\operatorname{Sp}}
\newcommand{\spectrum}{\operatorname{spec}}
\newcommand{\Lagrangian}{\operatorname{Lag}}

\newcommand{\GL}{{\operatorname{GL}}}

\newcommand{\inner}{{\operatorname{in}}}
\newcommand{\reg}{{\operatorname{reg}}}
\newcommand{\sing}{{\operatorname{sing}}}
\newcommand{\tot}{{\operatorname{total}}}
\DeclareMathOperator{\rank}{rank}
\DeclareMathOperator{\vspan}{span}
\newcommand{\idty}{{\mathbbm{1}}}
\newcommand{\iop}{{\mathbf{i}}}
\DeclareMathOperator{\supp}{supp}

\newcommand{\up}{+}                           
\newcommand{\dn}{-}                           
\newcommand{\pa}[1]{\hat{#1}}                 
\newcommand{\Vup}[1]{\cV_{#1}^{\up}}          
\newcommand{\Vdn}[1]{\cV_{#1}^{\dn}}          
\newcommand{\Hdn}[1]{H_{#1}^{\dn}}            
\newcommand{\nneg}{n_{-}}                     
\newcommand{\trunc}[1]{{#1}^{\flat}}          
\newcommand{\der}[1]{\dot{#1}}                
\newcommand{\Ein}[1]{\cE^{\inner}_{#1,\pa{#1}}}   
\newcommand{\Etot}[1]{\cE^{\tot}_{#1,\pa{#1}}}    
\newcommand{\Kreg}[1]{K^{\reg}_{#1,\pa{#1}}}      
\newcommand{\proofpart}[1]{\medskip\noindent\textup{\ref{#1}}\enspace}

\newif\ifextradetails
\extradetailstrue

\ifshownotes

\else

\fi

\newcommand{\drawGraph}[2]{
  \begin{tikzpicture}[
    vertex/.style={circle,fill,inner sep=0pt,minimum size=6pt},
    boldedge/.style={line width=2pt, draw=red}
  ]
    \foreach \vertex/\xrel/\yrel in {#1} {
      \node[vertex, label=above:\vertex] (\vertex) at (\xrel,\yrel) {};
    }
    \foreach \from/\to/\style in {#2} {
      \draw[\style] (\from) -- (\to);
    }
  \end{tikzpicture}
}

\makeatletter
\def\@captionfont{\normalfont\small}
\makeatother

\title[Oscillation for block Jacobi matrices on trees]{Oscillation Theory for Block Jacobi Matrices on Trees}
\author[G. Berkolaiko]{Gregory Berkolaiko}
\address{[G.\ Berkolaiko] Department of Mathematics, Texas A\&M University, College Station, TX 77843, USA}
\email{\href{mailto:gberkolaiko@tamu.edu}{gberkolaiko@tamu.edu}}

\author[J. Fillman]{Jake Fillman}
\address{[J.\ Fillman] Department of Mathematics, Texas A\&M University, College Station, TX 77843, USA}
\email{\href{mailto:fillman@tamu.edu}{fillman@tamu.edu}}

\author[D. Sims]{Danielle Sims}
\address{[D.\ Sims] Department of Mathematics, Texas A\&M University, College Station, TX 77843, USA}
\email{\href{mailto:daniellesims@tamu.edu}{daniellesims@tamu.edu}}


\begin{document}

\begin{abstract}
We prove an oscillation theorem for block Jacobi matrices on rooted finite trees: the number of eigenvalues strictly below a given spectral parameter is given by a sum of Duistermaat triple indices, one for each vertex of the tree; these indices take the place of the sign changes of a solution in Sturm's classical theorem. The result holds at degenerate eigenvalues and allows eigenvectors to vanish at vertices. For each vertex, we define a Cauchy data space that encodes the boundary data of solutions of the eigenvalue equation on the subtree below the vertex in question.  On a tree with nontrivial branching, unique continuation of eigenfunctions may fail, and the dimension of the solution space may vary with the energy. Nevertheless, we show that the Cauchy data spaces have constant dimension, are Lagrangian, and are smooth, increasing functions of the spectral parameter. We also give an energy oscillation result: the spectral flow of an associated family of unitary matrices  captures the eigenvalue counting function, with a correction counting the inner solutions, that is, the eigenvectors with vanishing Cauchy data at the root of the subtree. In an appendix, we show how to use these results and the calculus of Duistermaat indices to recover and slightly extend a gap labelling theorem for Jacobi matrices on a strip.
\end{abstract}

\maketitle

\hypersetup{
	linkcolor={black!30!blue},
	citecolor={black!30!blue},
	urlcolor={black!30!green}
}
 
\section{Introduction}
Oscillation theory is a family of results that connects the location of an eigenvalue in the spectrum to properties of the corresponding solution to the eigenvalue equation.  In its classical form \cite{Stu_jmpa36}, Sturm's oscillation theorem  states that the number of eigenvalues of a Sturm--Liouville problem lying below a given energy equals the number of sign changes of a suitable solution of the eigenvalue equation at that energy; we refer the reader to \cite{Hin_incol05} for a historical account and to \cite{Arn_fap85} for the symplectic point of view.  Among the applications of this result we mention two.  Oscillation theory can supply the negative index of a self-adjoint operator entering a stability criterion \cite{KapPro_book13}; see Section~\ref{sec:bg_stability}. Oscillation theory also furnishes a relationship between the integrated density of states of a one-dimensional operator and the rotation number of solutions, which is an important input in Johnson's gap labelling theorem \cite{Johnson1986JDE}.

This paper is concerned with block Jacobi matrices acting on a tree, and here both of the classical routes to an oscillation theorem run into difficulties.  The first route focuses on a real eigenvector and directly counts the number of times its sign changes across an edge.  On a tree, the archetypal result is Fiedler's theorem \cite{Fie_cmj75}: in the scalar case ($k=1$) with negative hopping terms, if the $j$th eigenvalue is simple and its eigenvector is everywhere nonvanishing, then that eigenvector changes sign across exactly $j-1$ edges.  This is the starting point of the discrete nodal domain literature, which we review in Section~\ref{sec:bg_eigen}.  For block Jacobi matrices with blocks of size $k \geq 2$, however, a sign change across an edge is not defined at all, since the eigenvector takes values in $\bbC^k$ at each vertex.

The second route replaces the eigenvector by a path of Lagrangian subspaces parametrized by the space variable. The count of sign changes is then replaced by a suitable index of the path, typically the Maslov index; this line of work is reviewed in Section~\ref{sec:bg_index}.  It is well-adapted to higher-dimensional solution spaces and does not require simplicity of the eigenvalue, but it is a \emph{space path} index: it measures the winding of the family of Lagrangian  planes as the space variable traverses an interval, and therefore requires that variable to be totally ordered.  A tree has a \emph{partial} order, but this is insufficient to define a single path along which a Lagrangian subspace winds.  Furthermore, unique continuation may fail for trees: a solution might not be determined by its data on a single edge.

Our resolution is to abandon space path indices altogether in favor of an index that is defined on each edge $(n,\pa{n})$, where $\pa{n}$ denotes the \emph{parent} of $n$, that is, the next vertex after $n$ on the path from $n$ to the root of the tree; we also include a fictitious vertex $\pa{N}$ to make some formulas and theorems easier to state and sometimes refer to $(N,\pa{N})$ as a \emph{stub}. Duistermaat's triple index $\Duistermaat(\cL_1,\cL_2,\cL_3)$, introduced in \cite{Dui_am76}, assigns an integer to any triple of Lagrangian subspaces of a fixed symplectic vector space. To each edge $(n,\pa{n})$ of the tree we attach a Lagrangian subspace $\cM_{n,\pa{n}}(\lambda)$, the \emph{Cauchy
  data space}, which records the boundary
data corresponding to solutions satisfying the eigenvalue equation on the subtree below the edge in question. 

Writing $\nneg$ for the number of negative eigenvalues (counted with multiplicity) and denoting the Jacobi matrix under consideration by $H$, our main result is the identity   
\begin{equation} \label{eq:osc_intro}
  \nneg(H-\lambda) = \sum_{n \in \cV} \Duistermaat\big(\cM_{n,\pa{n}}(\lambda), \cG_0, \cG_\infty\big),
\end{equation}
in which   $\cG_0 = \cK \oplus 0$ and $\cG_\infty = 0 \oplus \cK$ (where $\cK = \bbC^k$) are the two coordinate Lagrangian
subspaces in $\cK \oplus \cK$.  We emphasize that \eqref{eq:osc_intro} holds for every $\lambda \in \bbR$, regardless of whether
$\lambda$ is an eigenvalue and, if $\lambda$ is an eigenvalue, regardless of its multiplicity.
We also remark that \eqref{eq:osc_intro} recovers the classical nodal count for scalar coefficients on a path graph with negative hopping terms \cite{DamFil2023Gap, Simon2005Osc}. It even handles the degenerate case in which the solution vanishes at a vertex, recovering the \emph{generalized zero} convention that the discrete oscillation literature must otherwise impose by hand \cite{BOHNER1996804}; see Section~\ref{sec:sturm}.

Another contribution of this paper is the definition of $\cM_{n,\pa{n}}(\lambda)$ itself.  On a path graph, solutions obey unique continuation and there is a natural Lagrangian structure on the $k$-dimensional solution space.  On a tree with branching, unique continuation may fail and the solution space can have dimension larger than $k$, so it is not obvious that a $k$-dimensional, let alone Lagrangian, subspace records the relevant solution data.  Identifying the right definition of a Cauchy data space on an edge of a finite tree, and proving that the resulting subspaces are Lagrangian and depend smoothly and monotonically on $\lambda$ (Theorem~\ref{thm:properties_CDS}), is a substantial part of the work.

\subsection{Setting and main results} \label{sec:setting}
A \emph{graph} 
$\cG = (\cV,\cE)$ consists of a set of \emph{vertices} $\cV$ and a set of \emph{edges} $\cE \subseteq \cV \times \cV$; we write $u \sim v$ if and only if $(u,v) \in \cE$, and we assume throughout that $u \not\sim u$ and that $u \sim v \iff v \sim u$.
A \emph{path} from $u$ to $v$ is a finite sequence of vertices $u_0 = u, u_1, \ldots, u_\ell = v$ with $u_{j-1} \sim u_j$ for $1 \le j \le \ell$, and $\cG$ is \emph{connected} if any two distinct vertices can be joined by a path.
A \emph{tree} is a connected graph containing no \emph{cycle} (i.e., a path of length \(\ell \ge 3\) with \(u_0 = u_\ell\) and \(u_0, \ldots, u_{\ell-1}\) distinct).

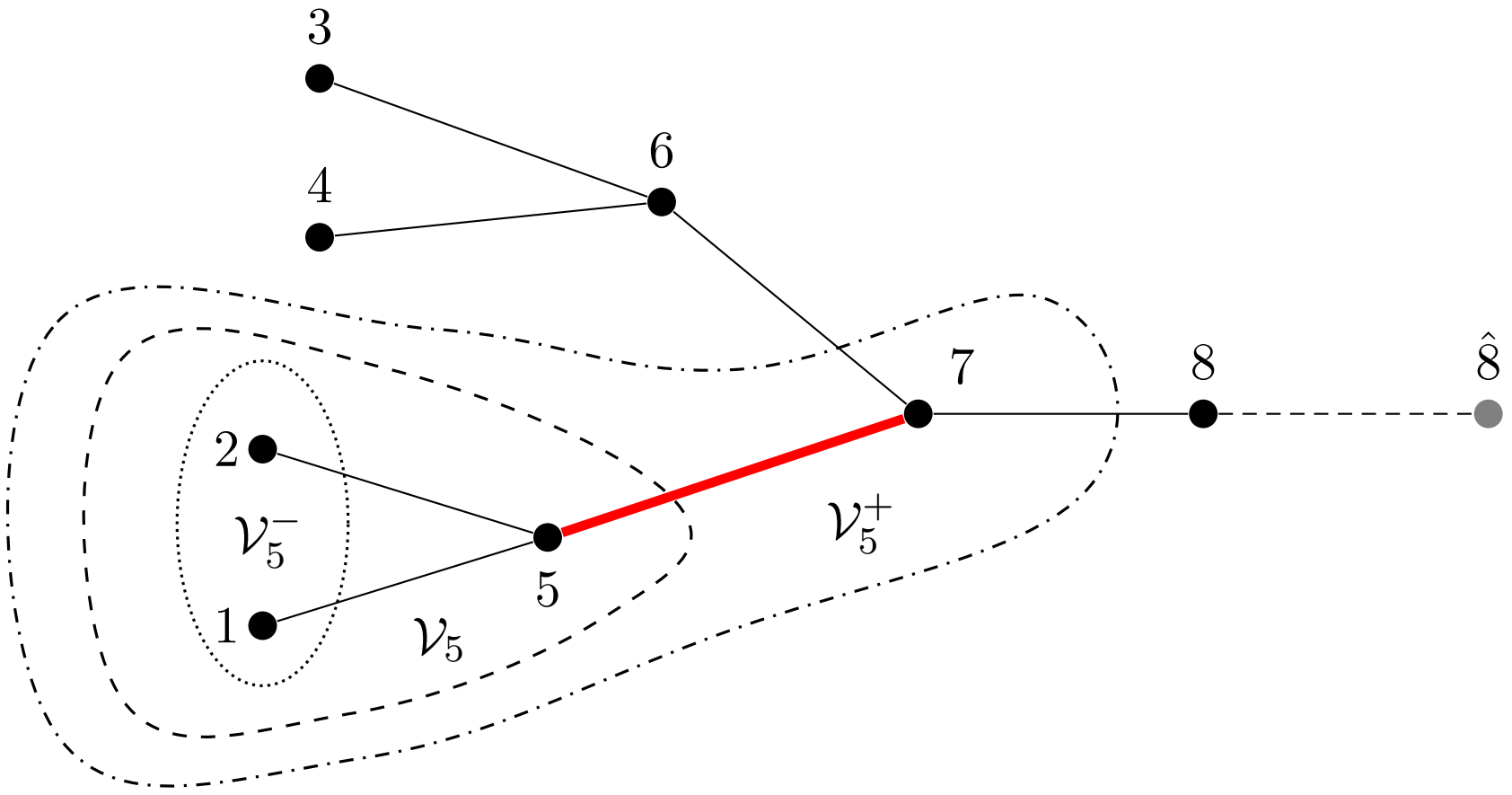
\begin{figure}[t]
\centering
\begin{tikzpicture}[xscale=2.1, yscale=1.3,
    vertex/.style={circle,fill,inner sep=0pt,minimum size=6pt},
    fict/.style={circle,fill=gray,inner sep=0pt,minimum size=6pt},
    boldedge/.style={line width=2pt, draw=red},
    set/.style={line width=0.6pt},
  ]
  \foreach \v/\x/\y/\pos/\d in {1/0/-1/left/-2.5pt, 2/0/0/left/-2.5pt, 3/0.2/2.1/above/0pt, 4/0.2/1.2/above/0pt,
                                5/1/-0.5/below/0pt, 6/1.4/1.4/above/0pt, 7/2.3/0.2/above right/0pt, 8/3.3/0.2/above/0pt}
    \node[vertex, label={[font=\small, label distance=\d]\pos:\v}] (\v) at (\x,\y) {};
  \node[fict, label=above:{\small$\pa{8}$}] (p8) at (4.3,0.2) {};
  \foreach \a/\b in {1/5, 2/5, 3/6, 4/6, 6/7, 7/8} \draw (\a) -- (\b);
  \draw[boldedge] (5) -- (7);
  \draw[densely dashed] (8) -- (p8);
  \draw[set, densely dotted] (0,-0.42) ellipse [x radius=0.3, y radius=0.92];
  \draw[set, dashed] plot[smooth cycle, tension=0.7]
    coordinates {(-0.5,-1.4) (-0.5,0.5) (0.45,0.45) (1.45,-0.3) (1.2,-0.95) (0.3,-1.5)};
  \draw[set, dash dot] plot[smooth cycle, tension=0.7]
    coordinates {(-0.72,-1.62) (-0.72,0.72) (0.6,0.68) (1.65,0.45) (2.75,0.85) (2.88,-0.25) (1.6,-1.05) (0.35,-1.75)};
  \node[font=\small] at (0.02,-0.5) {$\Vdn{5}$};
  \node[font=\small] at (0.62,-1.08) {$\cV_5$};
  \node[font=\small] at (2.1,-0.42) {$\Vup{5}$};
\end{tikzpicture}
\caption{A tree with \(N=8\) vertices and root \(8\), so that \(\pa{1}=\pa{2}=5\), \(\pa{3}=\pa{4}=6\), \(\pa{5}=\pa{6}=7\) and \(\pa{7}=8\). For \(n=5\), the dotted, dashed and dash-dotted curves enclose \(\Vdn{5}\), \(\cV_5\) and \(\Vup{5}\). The edge \((5,\pa{5})\), drawn in bold red, corresponds to the Cauchy data space \(\cM_{5,\pa{5}}(\lambda)\). The fictitious parent \(\pa{8}\) of the root is drawn in gray, joined to the root by a dashed stub.}
\label{fig:big_tree8}
\end{figure}

Let $\cT = (\cV,\cE)$ be a tree with \(N \in \bbN\) vertices, which we denote by  $\cV = [N] := \{1, 2, \ldots, N\}$. We call $N$ the \emph{root} of $\cT$.
We orient $\cT$ toward the root: every non-root vertex $n$ is joined to the root by a unique shortest path, and we write $n \prec m$ if $m \neq n$ lies on this path from $n$ to $N$.
The \emph{parent} $\pa{n}$ of $n$ is the next vertex after $n$ along that path.
A vertex that is not the parent of any vertex is called a \emph{leaf} of the tree.
For $n \in \cV$ we denote
\begin{equation} \label{eq:Vn_def}
\cV_n = \{ j \in \cV : j \prec n \text{ or }j=n\},
\end{equation}
as well as $\Vup{n} := \cV_n \cup \set{\pa{n}}$ and $\Vdn{n} := \cV_n \setminus \{n\}$. See Figure~\ref{fig:big_tree8}.

We will consider Jacobi matrices on the tree $\cT$ with matrix-valued coefficients. More precisely, fix $k \in \bbN$, denote 
$\cK = \bbC^k$, choose for each  \(n \in [N]\) a Hermitian
\begin{equation} \label{eq:Qn_Hermitian}
Q_n \in \Hermitian(k) :=\{A \in \bbC^{k \times k} : A = A^*\},
\end{equation}
and for each directed edge $(n,m) \in \cE$ choose an invertible
\begin{equation} \label{eq:Bnm_symmetry}
B_{nm} = B_{mn}^* \in \GL(k,\bbC).
\end{equation}
The corresponding Jacobi matrix acts on the Hilbert space $\cK^\cV = \{(\psi_j)_{j \in \cV} : \psi_j \in \cK\}$ and is defined by
\begin{equation} \label{eq:Hdef}
    [H\psi]_n = Q_n \psi_n + \sum_{m : m \sim n} B_{nm}\psi_m.
\end{equation}
We refer to the invertible matrices \(B_{nm}\) as the \emph{hopping terms}, and to the Hermitian matrices \(Q_n\) as the \emph{potential terms}. Jacobi matrices on trees have been studied elsewhere, for example \cite{ABKS2022PAFA, ABS2020AdvMath, BGVM2022IMRN, BBGVSS2024PNAS, BS2025PAFA, CSZ2021JMP, LMST2025preprint, Spier2026EJC}.

Given $\lambda \in \bbC$, we study solutions \(\psi\) of the eigenvalue equation $H\psi = \lambda \psi$, which at a non-root vertex $n$ we write as
\begin{equation}\label{eq:Hn_lambda}
    [(H-\lambda)\psi]_n := (Q_n -\lambda) \psi_n + B_{n\pa{n}}\psi_{\pa{n}} + \sum_{w: \pa{w}=n} B_{nw}\psi_w=0.
\end{equation}

Given $n \in \cV$ with $n \neq N$, the Cauchy data space corresponding to the edge $(n,\pa{n})$ is the subspace of $\cK \oplus \cK$ given by
\begin{equation} \label{eq:CDS_def}
        \cM_{n, \pa{n}}(\lambda) =  
    \Biggl\{ 
    \begin{bmatrix} 
        \psi_n \\  B_{n \pa{n}}\psi_{\pa{n}} 
    \end{bmatrix} 
    : \psi=(\psi_j)_{j\in \Vup{n}}
    \text{ satisfies \eqref{eq:Hn_lambda} for all } j\in \cV_n \Biggr\}.
\end{equation}
Since $\psi$ satisfies \eqref{eq:Hn_lambda} at $j = n$, the second entry equals $(\lambda - Q_n)\psi_n - \sum_{w: \pa{w} = n} B_{nw}\psi_w$, and \eqref{eq:CDS_def} may equivalently be written as
\begin{equation} \label{eq:CDS_second_form}
        \cM_{n,\pa{n}}(\lambda) 
        =
    \Biggl\{ 
    \begin{bmatrix} 
        \psi_n \\ (\lambda - Q_n)\psi_n - \sum_{w: \pa{w}=n} B_{nw} \psi_w 
    \end{bmatrix} 
    : (\psi_j)_{j\in \cV_n }
    \text{ satisfies \eqref{eq:Hn_lambda} for all } j \in \Vdn{n} \Biggr\}.
\end{equation}
The second form involves no data associated with $\pa{n}$, and we therefore use it to define the Cauchy data space at the root $N$ as well.
We continue to denote it by $\cM_{N,\pa{N}}(\lambda)$, treating $\pa{N}$ as a fictitious vertex attached to the root by an arbitrary hopping term $B_{N \pa{N}} = B_{\pa{N} N}^* \in \GL(k,\bbC)$.
Examples~\ref{ex:tree_8} and~\ref{ex:21_example} explain more about building such Cauchy data spaces.

As discussed above, the role of sign changes in classical oscillation theory will be played here by the \emph{Duistermaat index} $\Duistermaat(\cL_1,\cL_2,\cL_3)$ associated to a triple of Lagrangian subspaces, which we now define.
The notions of a \emph{Lagrangian} subspace of $\cK \oplus \cK$ and of a \emph{symplectic} transformation of that space are recalled in Section~\ref{sec:lagrange}.
The Lagrangian subspaces we need at present are the two coordinate planes
\begin{equation} \label{eq:G0Ginf_intro}
    \cG_0 := \cK \oplus 0, \qquad \cG_\infty := 0 \oplus \cK,
\end{equation}
together with the \emph{graph} of a Hermitian matrix $A \in \Hermitian(k)$:
\begin{equation} \label{eq:graphA_intro}
    \cG_A := \set{ \begin{bmatrix} u \\ Au \end{bmatrix} : u \in \cK }.
\end{equation}
Thus $\cG_0 = \cG_A$ for $A = 0$, whereas $\cG_\infty$ is not the graph of any Hermitian matrix. We also sometimes use $\cG_A$ (defined in the same way) to denote the graph of an arbitrary (not necessarily Hermitian) matrix $A$.

We use an axiomatic characterization: $\Duistermaat$ is uniquely determined by the following two properties (compare \cite[Theorem~1.1]{BerCoxLatSuk_cmb26}).
\begin{enumerate}[label={\rm(\alph*)}]
\item (Symplectic invariance) For any symplectic transformation $\mathsf{S}$ on $\cK \oplus \cK$ and any Lagrangian $\cL_1$, $\cL_2$, $\cL_3$,
    \begin{equation} \label{eq:symplectic_invariance}
    \Duistermaat(\sfS\cL_1, \sfS\cL_2, \sfS\cL_3)
    = \Duistermaat(\cL_1, \cL_2, \cL_3).
    \end{equation}
\item For any $A,B,C \in \Hermitian(k)$,
    \begin{equation} \label{eq:graph_index_prop}
    \Duistermaat(\cG_A,\cG_B,\cG_C) 
    = \nneg(B-A) - \nneg(C-A) + \nneg(C-B),
    \end{equation}
    where $\nneg$ denotes the number of negative eigenvalues of the Hermitian matrix, counted with multiplicity.
\end{enumerate}
The Duistermaat index takes values in \(\{0,1,\dots,k\}\).
Property (b) covers only triples of graphs, but every triple of Lagrangian subspaces can be mapped to a triple of graphs by a symplectic transformation, so (a) and (b) together determine $\Duistermaat$ on all triples; in particular on those involving $\cG_\infty$.
Section~\ref{sec:lagrange_props} collects the further properties of $\Duistermaat$ that we use; see \cite{BerCoxLatSuk_cmb26} for a systematic calculus for computing it.

\begin{figure}[t]
  \centering
  \begin{tikzpicture}[scale=1.2,
      axis/.style={->, gray, line width=0.4pt},
      Lone/.style={line width=1.4pt, blue!70!black},
      Ltwo/.style={line width=0.7pt, black},
      Lthree/.style={line width=0.7pt, black},
      arc/.style={densely dotted, line width=0.7pt},
    ]
    \def\R{1.35}    
    \def\r{1.0}     
    \def\rA{0.85}   
    \def\aTwo{12}   
    \def\aThree{78} 
    \newcommand{\duipanel}[4]{%
      \begin{scope}[xshift=#1cm]
        \draw[axis] (-1.05,0) -- (1.7,0) node[below, font=\scriptsize] {$\cG_0$};
        \draw[axis] (0,-1.05) -- (0,1.7) node[left, font=\scriptsize] {$\cG_\infty$};
        \draw[Ltwo] (\aTwo+180:\r) -- (\aTwo:\R);
        \draw[Lthree] (\aThree+180:\r) -- (\aThree:\R);
        \draw[Lone] (#2+180:\r) -- (#2:\R);
        \draw[arc] (\aTwo:\rA) arc[start angle=\aTwo, end angle=\aThree, radius=\rA];
        \draw[-stealth, line width=0.5pt] ({(\aTwo+\aThree)/2-2}:\rA) arc[start angle={(\aTwo+\aThree)/2-2}, end angle={(\aTwo+\aThree)/2+1}, radius=\rA];
        \draw[fill=white, line width=0.5pt] (\aTwo:\rA) circle (1.6pt);
        \fill (\aThree:\rA) circle (1.6pt);
        \ifcase#4
          \node[font=\small] at (\aTwo:\R+0.25) {$\cL_2$};
          \node[font=\small] at (\aThree:\R+0.25) {$\cL_3$};
          \node[font=\small] at (#2:\R+0.25) {$\cL_1$};
        \or\or
          \node[font=\small, above] at (\aTwo:\R) {$\cL_1{=}\cL_2$};
          \node[font=\small] at (\aThree:\R+0.25) {$\cL_3$};
        \or
          \node[font=\small] at (\aTwo:\R+0.25) {$\cL_2$};
          \node[font=\small, right] at (\aThree:\R) {$\cL_1{=}\cL_3$};
        \fi
        \node[font=\small] at (0.35,-1.35) {$\Duistermaat = #3$};
      \end{scope}}
    \duipanel{0}{\aTwo}{0}{2}
    \duipanel{3.5}{41}{1}{0}
    \duipanel{7.0}{\aThree}{1}{3}
    \duipanel{10.5}{140}{0}{0}
  \end{tikzpicture}
  \caption{Lagrangian subspaces of \(\bbC\oplus\bbC\) with real frames, drawn as lines in \(\bbR^2\), and the value of \(\Duistermaat(\cL_1,\cL_2,\cL_3)\). The dotted arc rotates \(\cL_2\) counterclockwise into \(\cL_3\), from the open circle (not counted) to the filled dot (counted), and \(\Duistermaat=1\) if it meets \(\cL_1\).}
  \label{fig:dui_lines}
\end{figure}
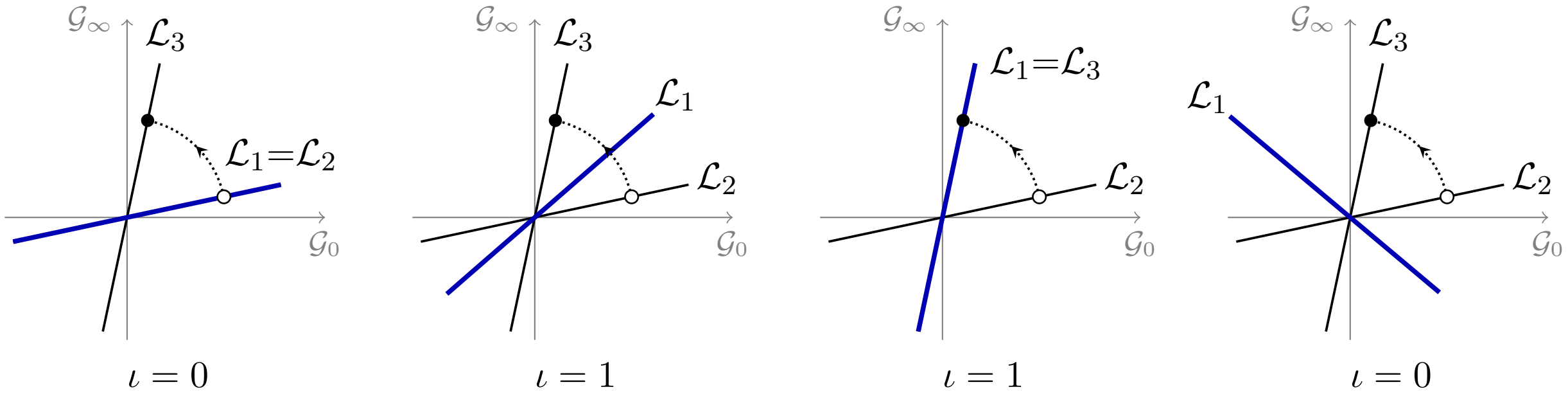

For \(k=1\) the index has a simple geometric meaning. A Lagrangian subspace of \(\bbC\oplus\bbC\) with a real frame can be identified with a line through the origin in \(\bbR^2\), and the increasing direction of Section~\ref{sec:lagrange} is counterclockwise rotation. For \(\cL_2\neq\cL_3\), the index \(\Duistermaat(\cL_1,\cL_2,\cL_3)\) equals \(1\) if \(\cL_1\) lies on the arc swept by a line rotating counterclockwise from \(\cL_2\) to \(\cL_3\), and \(0\) otherwise; see Figure~\ref{fig:dui_lines}. The arc includes \(\cL_3\) but not \(\cL_2\); if \(\cL_2=\cL_3\), the index is \(0\).
For general \(k\), \(\Duistermaat(\cL_1,\cL_2,\cL_3)\) is, informally, the smallest number of times, counted with multiplicity, that \(\cL_2\) must cross \(\cL_1\) when it is rotated in the positive direction into \(\cL_3\); this is made precise in Proposition~\ref{prop:Dui_minMaslov}. 

Our main result reads as follows.

\begin{theorem}\label{thm:osc}
Let \(H\) be defined by \eqref{eq:Qn_Hermitian}--\eqref{eq:Hdef}. For all $\lambda \in \bbR$,
    \begin{equation}
        \label{eq:osc}
        \nneg(H - \lambda)=
        \sum_{n \in \cV} \Duistermaat\big(\cM_{n,\pa{n}}(\lambda), \cG_0, \cG_\infty\big).
    \end{equation}
\end{theorem}

\begin{figure}[t]
\centering
\newcommand{\X}[1]{\csname Xpos#1\endcsname}
\newcommand{\edgedots}[5]{%
  \ifcase#1\relax
  \or \node[idx] at ($(#2,#3)!0.5!(#4,#5)$) {};
  \or \coordinate (edgemid) at ($(#2,#3)!0.5!(#4,#5)$);
      \node[idx] at ($(edgemid)!0.07cm!(#2,#3)$) {};
      \node[idx] at ($(edgemid)!0.07cm!(#4,#5)$) {};
  \fi}
\newcommand{\tree}[6]{%
  \pgfmathsetmacro{\xa}{#1-0.65*\s}\pgfmathsetmacro{\ya}{#2-1.5*\sy}
  \pgfmathsetmacro{\xb}{#1+0.65*\s}\pgfmathsetmacro{\yb}{#2-1.5*\sy}
  \pgfmathsetmacro{\xc}{#1}\pgfmathsetmacro{\yc}{#2-0.3*\sy}
  \pgfmathsetmacro{\xd}{#1}\pgfmathsetmacro{\yd}{#2+0.9*\sy}
  \pgfmathsetmacro{\xe}{#1}\pgfmathsetmacro{\ye}{#2+2.1*\sy}
  \draw[edg] (\xa,\ya) -- (\xc,\yc) (\xb,\yb) -- (\xc,\yc) (\xc,\yc) -- (\xd,\yd) -- (\xe,\ye);
  \edgedots{#3}{\xa}{\ya}{\xc}{\yc}
  \edgedots{#4}{\xb}{\yb}{\xc}{\yc}
  \edgedots{#5}{\xc}{\yc}{\xd}{\yd}
  \edgedots{#6}{\xd}{\yd}{\xe}{\ye}
  \foreach \p in {(\xa,\ya),(\xb,\yb),(\xc,\yc),(\xd,\yd)} \node[vtx] at \p {};
}
\begin{tikzpicture}[
    vtx/.style={circle, fill=black, inner sep=0pt, minimum size=4.5pt},
    idx/.style={circle, draw=red, fill=white, inner sep=0pt, minimum size=3.6pt, line width=0.6pt},
    edg/.style={line width=0.6pt},
    eig/.style={dashed, line width=0.6pt},
    hof/.style={densely dotted, line width=0.6pt},
    both/.style={dash dot, line width=0.6pt},
  ]
  \def\w{1.35}     
  \def\h{0.30}      
  \def\s{0.38}      
  \def\sy{0.58}     
  \def\ytree{3.6}   

  \foreach \j in {0,...,11} {
    \pgfmathsetmacro{\new}{\j*\w}
    \expandafter\xdef\csname Xpos\j\endcsname{\new}
  }

  \foreach \j/\st/\lab in {1/eig/{-0.23}, 2/hof/{0.09}, 3/eig/{0.77}, 4/hof/{1.09}, 5/both/{1.5},
                          6/both/{2.5}, 7/hof/{2.91}, 8/eig/{3.23}, 9/hof/{3.91}, 10/eig/{4.23}} {
    \draw[\st] (\X{\j}, 0) -- (\X{\j}, {\ytree+2.2*\sy});
    \node[below, font=\scriptsize] at (\X{\j}, 0) {$\lab$};
  }

  \draw[line width=0.5pt] (0,0) -- (\X{11},0);
  \draw[line width=0.5pt] (0,0) -- (0,8.6*\h);
  \foreach \y in {0,2,4,6,8} {
    \draw (0,\y*\h) -- (-0.08,\y*\h) node[left, font=\scriptsize] {$\y$};
  }
  \node[rotate=90, font=\small] at (-0.75, 4*\h) {$n_-(H_4-\lambda)$};
  \node[font=\small] at ({\X{11}/2}, -0.75) {$\lambda$};

  \foreach \i/\t/\a/\b/\c/\d in {0/0/0/0/0/0, 1/1/0/0/0/1, 2/1/0/0/1/0, 3/2/0/0/1/1, 4/2/0/0/2/0,
                                 5/4/1/1/1/1, 6/6/2/2/0/2, 7/6/2/2/1/1, 8/7/2/2/1/2, 9/7/2/2/2/1,
                                 10/8/2/2/2/2} {
    \pgfmathtruncatemacro{\ip}{\i+1}
    \draw[line width=1.4pt, line cap=rect] (\X{\i},\t*\h) -- (\X{\ip},\t*\h);
    \pgfmathsetmacro{\xm}{(\X{\i}+\X{\ip})/2}
    \tree{\xm}{\ytree}{\a}{\b}{\c}{\d}
  }
  \foreach \j/\lo/\hi in {1/0/1, 3/1/2, 5/2/4, 6/4/6, 8/6/7, 10/7/8} {
    \draw[line width=1.4pt, line cap=rect] (\X{\j},\lo*\h) -- (\X{\j},\hi*\h);
  }

  \begin{scope}[font=\tiny]
    \pgfmathsetmacro{\xm}{\X{1}/2}
    \node[below] at ({\xm-0.65*\s}, {\ytree-1.5*\sy}) {1};
    \node[below] at ({\xm+0.65*\s}, {\ytree-1.5*\sy}) {2};
    \node[right] at ({\xm}, {\ytree-0.3*\sy}) {3};
    \node[right] at ({\xm}, {\ytree+0.9*\sy}) {4};
  \end{scope}
\end{tikzpicture}
\caption{Eigenvalue counting function \(\nneg(H_4-\lambda)\) for the Jacobi matrix on the 2-1 tree of Example~\ref{ex:21_example}, with \(k=2\); the horizontal axis is not to scale. In each interval between consecutive marked values of \(\lambda\), the number of dots on the edge \((n,\pa{n})\) of the tree is \(\Duistermaat(\cM_{n,\pa{n}}(\lambda),\cG_0,\cG_\infty)\), with the root contribution drawn on the stub. By Theorem~\ref{thm:osc} the dots add up to the height of the staircase. Dashed lines mark eigenvalues of \(H_4\) only, dotted lines eigenvalues of the restriction of \(H_4\) to the vertices \(1,2,3\) only, and dash-dotted lines eigenvalues of both, which carry inner solutions. At a dashed line the stub gains a dot; at a dotted line a dot moves from the stub to the edge \((3,4)\), and the total is unchanged.}
\label{fig:staircase_trees}
\end{figure}
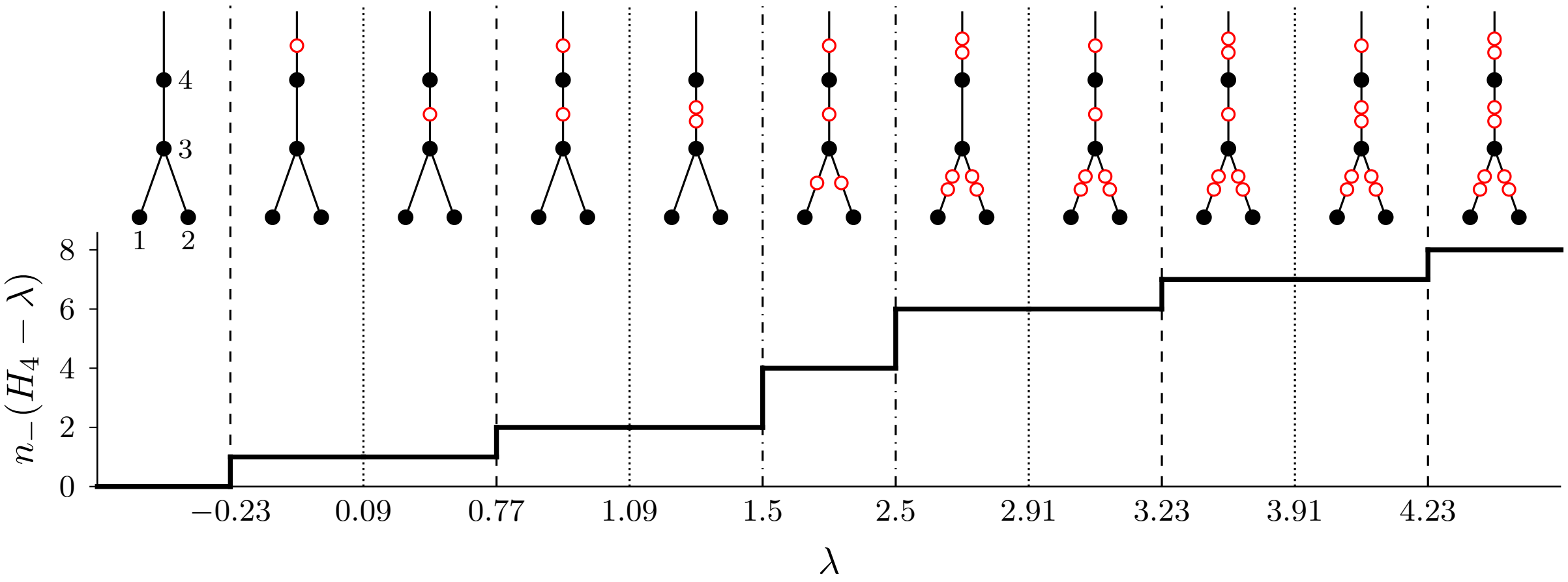

Theorem~\ref{thm:osc} is proved in Section~\ref{sec:main}.
Figure~\ref{fig:staircase_trees} illustrates Theorem~\ref{thm:osc} for all \(\lambda\) at once.

We now state the two results from which Theorem~\ref{thm:osc} is derived.
For a subset $\cW \subseteq \cV $, we denote by $\cP_{\cW}: \cK^\cV \to \cK^\cW$ the restriction map that truncates coordinates outside of $\cW$. Its adjoint $\cP_\cW^*$ is then the inclusion map that adds a zero to each coordinate not in $\cW$.
For a given $n$, we denote the restrictions of $H$ to $\cV_n$ and $\Vdn{n}$ by
\begin{equation}
    H_n:= \cP_{\cV_n} H\cP_{\cV_n}^*, \qquad \Hdn{n}:= \cP_{\Vdn{n}} H\cP_{\Vdn{n}}^*.
\end{equation}
We also define rectangular restrictions $S_n:\cK^{\cV_n} \to \cK^{\Vup{n}}$ by
\begin{equation} \label{eq:S_n def}
    S_n := \cP_{\Vup{n}} H\cP_{\cV_n}^*, \quad S_n^* =  \cP_{\cV_n} H \cP_{\Vup{n}}^*.
\end{equation}
We build \(S_N\) (resp.\ \(S_N^*\)) the same way but with an additional row (resp.\ column) corresponding to the fictitious vertex $\pa{N}$.
None of our results depends on the choice of $B_{N\pa{N}}$. For instance, it does not appear in \eqref{eq:CDS_second_form}.

\begin{remark}
In the next theorem and throughout the text, we write $S_n - \lambda$ as a shorthand for $S_n - \lambda j $ where $j:\cK^{\cV_n} \hookrightarrow \cK^{\Vup{n}} $ denotes the natural inclusion.
The pair $(S_n, S_n^*)$ can be thought of as an analogue of a minimal symmetric operator and its adjoint in the extension theory of unbounded operators, for which we refer to \cite{Schmudgen_unboundedSAO, BehHasDeS_boundarytriples}. Rectangular truncations such as $S_n^*$ also naturally appear in numerical analysis, as their singular values can be used to avoid spectral pollution in computations \cite{DaviesPlum2004IMAJNA}; see also \cite{ CWCL2024JST, CEF2026CAMS} as well as \cite{Colbrook2026Book} for a textbook discussion. 
\end{remark}

The following theorem is what makes the Cauchy data spaces useful for counting eigenvalues: it converts the intersections of $\cM_{n,\pa{n}}(\lambda)$ with $\cG_0$ and $\cG_\infty$ into multiplicities of $\lambda$ as an eigenvalue of the truncations $H_n$ and $\Hdn{n}$.

\begin{theorem} \label{thm:dimension_jump}
     For any $\lambda \in \mathbb{C}$, 
     \begin{equation}
    \dim \ker(H_n-\lambda) = \dim (\cM_{n, \pa{n}}(\lambda)\cap \cG_0) + \dim\ker(S_n-\lambda),
\end{equation}
\begin{equation} \label{eq:dim_Hn-_Minf+Sn}
     \dim \ker(\Hdn{n} -\lambda) = \dim (\cM_{n, \pa{n}}(\lambda)\cap \cG_{\infty}) + \dim\ker(S_n-\lambda).
\end{equation} 
In particular,
\begin{equation}
    \dim \ker (H_n-\lambda) - \dim \ker (\Hdn{n} -\lambda) = \dim (\cM_{n, \pa{n}}(\lambda)\cap \cG_0) - \dim (\cM_{n, \pa{n}}(\lambda)\cap \cG_\infty).
\end{equation}
\end{theorem}

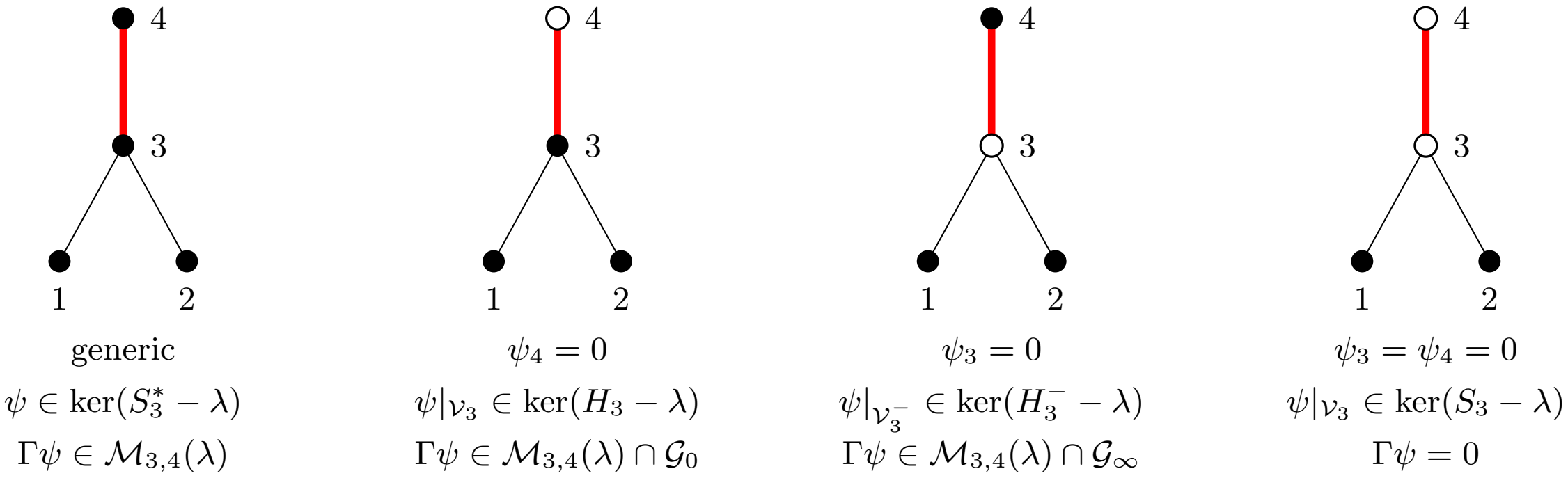
\begin{figure}[t]
\centering
\begin{tikzpicture}[scale=1.1,
    vertex/.style={circle,fill,inner sep=0pt,minimum size=6pt},
    zero/.style={circle,draw,fill=white,inner sep=0pt,minimum size=6pt,line width=0.6pt},
    boldedge/.style={line width=2pt, draw=red},
    row/.style={font=\scriptsize, anchor=base},
  ]
  \newcommand{\slice}[8]{%
    \begin{scope}[xshift=#1cm]
      \coordinate (a) at (-0.55,-1.0); \coordinate (b) at (0.55,-1.0);
      \coordinate (c) at (0,0); \coordinate (d) at (0,1.1);
      \draw (a) -- (c) -- (b);
      \draw[boldedge] (c) -- (d);
      \node[#2, label={[font=\scriptsize]below:$1$}] at (a) {};
      \node[#3, label={[font=\scriptsize]below:$2$}] at (b) {};
      \node[#4, label={[font=\scriptsize]right:$3$}] at (c) {};
      \node[#5, label={[font=\scriptsize]right:$4$}] at (d) {};
      \node[row] at (0,-1.85) {#6};
      \node[row] at (0,-2.3) {#7};
      \node[row] at (0,-2.75) {#8};
    \end{scope}}
  \slice{0}{vertex}{vertex}{vertex}{vertex}
    {generic}{$\psi\in\ker(S_3^*-\lambda)$}{$\Gamma\psi\in\cM_{3,4}(\lambda)$}
  \slice{3.75}{vertex}{vertex}{vertex}{zero}
    {$\psi_4=0$}{$\psi|_{\cV_3}\in\ker(H_3-\lambda)$}{$\Gamma\psi\in\cM_{3,4}(\lambda)\cap\cG_0$}
  \slice{7.5}{vertex}{vertex}{zero}{vertex}
    {$\psi_3=0$}{$\psi|_{\Vdn{3}}\in\ker(\Hdn{3}-\lambda)$}{$\Gamma\psi\in\cM_{3,4}(\lambda)\cap\cG_\infty$}
  \slice{11.25}{vertex}{vertex}{zero}{zero}
    {$\psi_3=\psi_4=0$}{$\psi|_{\cV_3}\in\ker(S_3-\lambda)$}{$\Gamma\psi=0$}
\end{tikzpicture}
\caption{Solutions \(\psi\in\ker(S_3^*-\lambda)\) and their Cauchy data \(\Gamma\psi=[\psi_3,B_{34}\psi_4]^\top\) on the bold edge. Hollow vertices mark \(\psi_j=0\). The second and third panels illustrate Lemma~\ref{lemma:cauchy_slices}; the last panel is an inner solution.}
\label{fig:slices}
\end{figure}

Theorem~\ref{thm:dimension_jump} is proved in Section~\ref{sec:CDS_basics}.
The term $\dim\ker(S_n-\lambda)$ is precisely the correction due to the failure of unique continuation: it counts the \emph{inner solutions} at $\lambda$, those living on the subtree below $n$ and invisible from the edge $(n,\pa{n})$ (see Remark~\ref{rem:inner} and Figure~\ref{fig:slices}).
It vanishes for all but finitely many $\lambda$, and Example~\ref{ex:21_example} exhibits values of $\lambda$ at which it does not.

We next record the fundamental properties of the dependence of $\cM_{n,\pa{n}}(\lambda)$ on $\lambda$.
The notions of a \emph{smooth} and of an \emph{increasing} path of Lagrangian subspaces are made precise in Section~\ref{sec:lagrange}.
\begin{theorem}[Properties of the Cauchy data spaces] 
  \label{thm:properties_CDS}
  For all $n$, the following hold:
  \begin{enumerate}[label={\rm(\alph*)}]
  \item \label{item:CDS_smooth}
    $\cM_{n, \pa{n}}(\lambda)$ depends smoothly on $\lambda \in \bbC$.
  \item \label{item:CDS_Lagrangian}
    For every $\lambda \in \bbR$, the subspace \(\cM_{n, \pa{n}}(\lambda)\) is Lagrangian.
  \item \label{item:CDS_increasing}
    The path $\bbR \ni \lambda \mapsto \cM_{n, \pa{n}}(\lambda)$ is increasing.
  \item \label{item:CDS_Herm_graph}
  $\cM_{n,\pa{n}}(\lambda)$ is the graph of a Hermitian matrix for all but finitely many $\lambda \in \bbR$.
Furthermore, for all  $\lambda \notin \spectrum \Hdn{n} $,  \(\cM_{n, \pa{n}}(\lambda)\) is the graph of
    \begin{equation} \label{eq:Mclosed}
    M_{n,\pa{n}}(\lambda) \;=\; \lambda\idty - Q_n + \bb^{*}\big(\Hdn{n}-\lambda\idty\big)^{-1}\bb
\end{equation}
where $\bb : \cK \to \cK^{\Vdn{n}}$ is given by
\begin{equation} \label{eq:bdef}
    (\bb x)_w = \begin{cases} B_{wn}\,x & \pa{w} = n, \\ 0 & \text{otherwise}. \end{cases}
\end{equation}

  \end{enumerate}
\end{theorem}

Theorem~\ref{thm:properties_CDS} is proved in Section~\ref{sec:CDS_properties}.
At a value for which unique continuation fails on the subtree below $n$, the corresponding solution space jumps in dimension, so one might expect $\cM_{n,\pa{n}}(\lambda)$ to jump as well. It does not: the discontinuity is absorbed entirely by the inner solutions, which carry zero Cauchy data and are therefore invisible to $\cM_{n,\pa{n}}(\lambda)$. Also, in part~\ref{item:CDS_Herm_graph}, the matrix $M_{n,\pa{n}}(\lambda)$ is essentially the Dirichlet-to-Neumann map of the subtree below \(n\), given by a Schur complement formula \cite[Theorem~3.2]{CurtIngMor_lia98}.
The idea of using the Cauchy data space as an extension of the Dirichlet-to-Neumann map that remains well defined on \(\spectrum \Hdn{n}\) can be traced back to \cite[Ch.~7, \S1.4]{ColindeVerdiere_graphes}.

Theorem~\ref{thm:osc} is a \emph{space oscillation} result: \(\lambda\) is fixed and the indices are summed over the vertices.
Theorems~\ref{thm:dimension_jump} and~\ref{thm:properties_CDS} also yield an \emph{energy oscillation} result, in which the vertex \(n\) is fixed and \(\lambda\) varies.
We will formulate this result in terms of the spectral flow \cite{Doll2023Spectral} of the unitary matrices
\begin{equation}\label{eq:U_intro}
    U(\cL) := (X+\iop Y)(X-\iop Y)^{-1},
\end{equation}
where \([X,Y]^\top\) is a frame of the Lagrangian subspace \(\cL\), 
see Section~\ref{sec:lagrange}.

\begin{corollary}\label{cor:specflow}
Let \(n \in \cV\), and let \(U^\lambda :=
U\big(\cM_{n,\pa{n}}(\lambda)\big)\).  As \(\lambda \in \bbR\) increases, the eigenvalues of \(U^\lambda\) move counterclockwise around the unit circle with positive speed. For every \(\hat\lambda \in \bbR\),
\begin{equation}\label{eq:specflow_count}
  \nneg(H_n-\hat\lambda)
  = \operatorname{Sf}\big(\lambda \in (-\infty,\hat\lambda) \mapsto U^\lambda \text{ through } 1\big) + \sum_{\lambda<\hat\lambda}\dim\ker(S_n-\lambda),
\end{equation}
where the spectral flow of the strictly monotone path $U^\lambda$ is
\begin{equation}\label{eq:Sf_def}
  \operatorname{Sf}\big(\lambda \in (-\infty,\hat\lambda) \mapsto U^\lambda \text{ through } 1\big) := \sum_{\lambda<\hat\lambda} \dim\ker\big(U^\lambda-\idty\big),
\end{equation}
and each sum in \eqref{eq:specflow_count} and \eqref{eq:Sf_def} has only finitely many nonzero terms.
\end{corollary}

Corollary~\ref{cor:specflow} is proved in Section~\ref{sec:main} and says that the spectral flow counts the
eigenvalues of \(H_n\) below \(\hat\lambda\), missing only the inner
solutions; see Fig.~\ref{fig:Spec_flow_12} for an example.  On a path
graph, there are no inner solutions, and Corollary~\ref{cor:specflow}
reduces, up to conventions, to \cite[Theorem~1]{Sch_mpej07}; see also
\cite[Theorem~9.1]{SchUrb_ejde20} and \cite[Theorem~2.4.2]{Doll2023Spectral}.  The correction by inner solutions
in \eqref{eq:specflow_count} should not be confused with the one in
the space oscillation formula of Baranzini and Beschastnyi
\cite[Theorem~1]{BarBes_pm24} for path graphs.  There, the correction
accounts for solutions vanishing at the vertex \(n\); in
Theorem~\ref{thm:osc} this is absorbed into the Duistermaat index; cf.\ Figure~\ref{fig:dui_lines}.

\subsection{Existing results and applications of oscillation theory on graphs} \label{sec:background}

We now describe the two existing approaches to oscillation theory, between which our result sits, and some applications that motivate such theorems.

\subsubsection{Eigenfunction-based oscillation theory on graphs} \label{sec:bg_eigen}
The first of the two existing approaches works with a corresponding real eigenvector directly, counting either  sign changes or nodal domains. For a scalar Jacobi matrix on a tree with negative hopping terms, Fiedler \cite{Fie_cmj75, Fie_cmj75b} established an analogue of Sturm's theorem: if the $j$th eigenvalue (counting from the bottom) is simple and a corresponding nontrivial eigenvector does not vanish at any vertex, then any real eigenvector changes sign across exactly $j-1$ edges. On a graph with cycles, the number of sign changes is no longer determined by the position of the eigenvalue alone, and one instead tries to establish two-sided estimates. Courant-type upper bounds go back to Friedman \cite{Fri_dmj93} and to the discrete nodal domain theorems of \cite{DavGlaLeySta_laa01, Biy_laa03}.  Such results have been sharpened through the nodal decompositions of Urschel and McKenzie \cite{Urs_laa18, MckUrs_imrn24} and, more recently, by Friedman, Ling and Saha \cite{FriLinSah_prep26}. Lower bounds involving the first Betti number of the graph were obtained in \cite{Ber_cmp08}; see also \cite[Section~8]{BerBroGor_prep25}. Exact formulas are available through the magnetic interpretation of the nodal count \cite{Ber_apde13, Col_apde13},  the cycle intersection form \cite{BroDevFer_siamjam16, BerBroGor_prep25}, and  the Morse index of an equipartition energy \cite{BerRazSmi_jpa12, Men_prep26}.  Inspired by quantum chaos, another line of work studies the statistics of the nodal count  \cite{GnuSmiWeb_wrm04, BanOreSmi_incoll08, Ban_ptrsa14, AloBanBer_cmp17, AloBanBer_em22, AloGor_jst25, AloMikUrs_prep25}; some of these references work in the setting of metric rather than discrete graphs, but the underlying principles are similar. Considerable effort has gone into quantifying what happens when Fiedler's two hypotheses fail \cite{XuYau_jc12, GeLiu_cvpde23, DeiPutTud_acha23}.

By comparison, our results are new in two ways. First, \eqref{eq:osc_intro} holds at every real $\lambda$, whether or not $\lambda$ is an eigenvalue, whatever its multiplicity may be, and whether or not the associated eigenvectors vanish at vertices. Even in the scalar case, this says more than Fiedler's theorem, whose two hypotheses cannot be dropped from the classical statement. Second, we allow matrix-valued coefficients, for which the notion of a sign change is unavailable.

\subsubsection{Index-based oscillation theory on
  intervals} \label{sec:bg_index} The second approach trades the
eigenvector for a path of Lagrangian subspaces and the sign count for
an index of that path.  In the scalar second-order setting this is the
classical Pr\"ufer angle and its rotation number in a symplectic
disguise; for systems the relevant object is the Maslov index
\cite{Arn_fap85,RobSal_t93,CapLeeMil_cpam94}.  Oscillation theorems in
which the eigenvalue count of a linear Hamiltonian differential system on an
interval is identified with a Maslov index appear in
\cite{JonLatSuk_pams17, HowLatSuk_jmaa17, How_jmaa21,
  HowSuk_jdde24}; see also \cite{DenJon_tams11} for a multi-dimensional statement. The discrete counterpart of this theory on an interval (or, equivalently, a path graph) is
well developed; see, for example, the monograph \cite{SDSbook}. The scalar case is discussed in \cite{Simon2005Osc, DamanikFillman_1dSchroedI} with an adaptation to singular coefficients \cite{DamFilZha2023JST}.
For linear Hamiltonian difference systems,  Kratz used a notion of disconjugacy from Bohner and Hartman to identify the eigenvalue count with the number of focal points \cite{KratzDO, BOHNER1996804, Hartman}. Elyseeva interpreted Kratz's disconjugacy in terms of pairs of Lagrangian subspaces on the interval using a comparative index \cite{elyseeva_09} which, in particular, has connections with the Kashiwara index \cite[Remark~2.8]{elyseeva_cyclicsums}, a close relative to the Duistermaat index \cite{Fur_jgp04, ZhoWuZhu_fmc18, BerCoxLatSuk_cmb26}.
For block Jacobi matrices, Schulz-Baldes and Urban \cite{SchUrb_ejde20} related the eigenvalue count to the oscillations of the matrix Pr\"ufer phase along the interval at fixed energy, for energies outside a finite exceptional set; Baranzini--Beschastnyi \cite{BarBes_pm24} and Markovic--Schulz-Baldes \cite{MarSch_unpub26} later removed this restriction.
The multiplicities entering the discrete theory are
defined through explicit case distinctions, and a benefit of working
with the Duistermaat index is that it replaces such prescriptions by a
single quantity that handles the degenerate configurations of its own
accord; see Section~\ref{sec:sturm} for further illustration.

The interval oscillation results discussed above are set on a finite or infinite interval (or path graph) since Maslov indices, focal point counts, and rotation numbers are all quantities associated with a path-like family, which a tree does not provide.  The sum in \eqref{eq:osc_intro} takes that role, so we may regard it as a Maslov index for the branching paths of a tree.

\subsubsection{Application: stability of stationary solutions of nonlinear equations} \label{sec:bg_stability}
Start with a nonlinear equation with a known stationary or solitary-wave solution and linearize about it.   The number of negative eigenvalues of the associated self-adjoint Hessian is an important ingredient in a stability analysis, and  oscillation theorems can determine this from nodal data. This is the mechanism behind the Vakhitov--Kolokolov criterion \cite{VakKol_rqe73} and, in a more general form,  the stability theory of Grillakis, Shatah and Strauss \cite{GriShaStr_jfa87}; see \cite{KapPro_book13} for a systematic account. A similar pathway has been followed on graphs for networks of coupled oscillators, such as the Kuramoto model and its non-homogeneous variants \cite{BroDev_siamjam14, BroDevFer_siamjam16, BerBroGor_prep25}. We add one observation: subtracting two instances of \eqref{eq:osc_intro} expresses the number of eigenvalues of $H$ in an interval as a sum of differences of Duistermaat indices. Such a count may be of use when the eigenvalues that decide stability lie in a spectral gap rather than below the whole spectrum, as is the case for the discrete nonlinear Dirac equation \cite{CueKevSax_jpa15}.
We do not pursue this here.

\subsection{Organization of the paper}

Section~\ref{sec:lagrange} collects what we need about Lagrangian subspaces, paths of such subspaces, crossing forms, and  the Duistermaat index.
Section~\ref{sec:CDS_basics} develops the basic theory of the Cauchy data spaces $\cM_{n,\pa{n}}(\lambda)$ on a tree, including the proof of Theorem~\ref{thm:dimension_jump}, which relates the intersections of $\cM_{n,\pa{n}}(\lambda)$ with the two coordinate planes to the kernels of the truncations $H_n$ and $\Hdn{n}$.
We then establish the basic properties of the Cauchy data spaces (Theorem~\ref{thm:properties_CDS}) in Section~\ref{sec:CDS_properties}.
Section~\ref{sec:main} assembles these ingredients into proofs of the main results: Theorem~\ref{thm:osc} and  Corollary~\ref{cor:specflow}.
Finally, Section~\ref{sec:computation} works through an example in detail and illustrates the results numerically. Appendix~\ref{sec:path_gap} specializes the apparatus of this work to path graphs and shows that Theorem~\ref{thm:osc} yields Sturm's oscillation theorem and a gap labelling theorem for block Jacobi matrices on a strip.

\subsection*{Acknowledgements}
We are extremely grateful to Selim Sukhtaiev, who suggested the question
that led to the development of this project.
The authors thank Anton Gorodetski, Peter Howard,
Victor Kleptsyn,
Grigorii Monakov, Hermann Schulz-Baldes and Alim Sukhtayev for helpful conversations.
G.B. and D.S. were supported in part by the National Science Foundation grant DMS-2510345.
J.F.\ was supported in part by the National Science Foundation grant DMS-2513006 and Simons Foundation grant MPS-TSM-00013720.

\subsection*{AI Declaration} AI models were used in the course of writing this paper for copy editing and proofreading, as well as suggesting simplifications and corrections to some arguments. The authors assume responsibility for the correctness and accuracy of all statements and references herein.

\section{Lagrangian Spaces and the Duistermaat Index} \label{sec:lagrange}

\subsection{Lagrangian Subspaces} \label{sec:lagrange_subspaces}

Let us first review some basic results and definitions regarding symplectic vector spaces and Lagrangian subspaces.
Fix $k \in \bbN$ and put $\cK = \bbC^k$. We view $\cK \oplus \cK = \{(u_1, u_2) : u_j \in \cK, \ j =1,2\}$ as a symplectic vector space with respect to the skew-Hermitian form
\begin{equation}
  \label{eq:sym_form_def}
  \omega(u,v) 
  := \langle u_1, v_2\rangle_{\cK} - \langle u_2, v_1\rangle_{\cK}, \quad  \omega(u,v) = - \overline{\omega(v,u)}
\end{equation}
where we write $u = [u_1,u_2]^\top$ and $v=[v_1,v_2]^\top$ for general elements of $\cK \oplus \cK$ and inner products are conjugate-linear in the first argument. This structure is commonly referred to as a Hermitian symplectic form; see \cite{Har_jpa00}. We can also represent the form \(\omega\) by the \(2k \times 2k\) skew-symmetric matrix  
\begin{equation}
	\label{eq:sym_form_matrix}
	 \Omega := \begin{bmatrix}
	0 & \idty\\
	-\idty & 0
	\end{bmatrix},
\end{equation}
where $\idty$ denotes the identity operator.
  A linear transformation $\mathsf{S}$ on $\cK \oplus \cK$ is called \emph{symplectic} if it preserves the form $\omega$, namely $\omega(u,v) = \omega(\mathsf{S}u, \mathsf{S}v)$. 

The \emph{symplectic complement} of a subspace $\cL$, denoted $\cL^\omega$, is given by $\cL^\omega = \{v \in \cK \oplus \cK : \omega(u,v)=0  \ \forall u \in \cL\}$.
We say that $\cL$ is \emph{isotropic} if $\cL \subseteq \cL^\omega$ and \emph{Lagrangian} if $\cL^\omega = \cL$ and write $\Lagrangian(k,\bbC)$ for the set of Lagrangian subspaces of $\cK \oplus \cK$.
The graph $\cG_A$ of a Hermitian matrix $A$, defined in \eqref{eq:graphA_intro}, is a Lagrangian subspace, as are the two coordinate planes $\cG_0$ and $\cG_\infty$ of \eqref{eq:G0Ginf_intro}.

A \(k\)-dimensional subspace \(\cL \subseteq \cK \oplus \cK\) can be described by a 
\emph{frame}, that is, an injective linear operator
    \begin{equation} \label{eq:frame}
    Z = \begin{bmatrix} X \\ Y
    \end{bmatrix}: \cK \rightarrow \cK \oplus \cK
    \end{equation}
whose range is \(\cL\). Abusing notation, we sometimes write the frame in-line as $[X,Y]^\top$, which should be interpreted as \eqref{eq:frame}, that is, stacking $X$ and $Y$ without transposing them.
The subspace \(\cL\) does not uniquely determine a frame, since  \(ZC\) is also a frame for \(\cL\) for any \(C \in \GL(k, \bbC)\). 
The subspace \(\cL\) is Lagrangian if and only if \(X^*Y = Y^*X\) holds, in which case we call the frame \(Z\) Lagrangian. 
Additionally, if \(Z\) is a Lagrangian frame and \(T\) is a symplectic transformation on $\cK \oplus \cK$, then \(TZ\) is a Lagrangian frame. Indeed, since \(T\) is invertible and preserves the form \(\omega\), for Lagrangian \(\cL\) with frame \(Z\), \(T\cL\) will be Lagrangian and \(\Ran(TZ)=T\cL\).

Lagrangian subspaces are often described by unitary matrices rather than by frames, a point of view used in Corollary~\ref{cor:specflow} and Figure~\ref{fig:Spec_flow_12}.
This identification goes back to Bott~\cite{Bot_cpam56}; we use it in the following form, proved in \cite[Propositions~1 and~2]{Sch_laa12}.

\begin{prop}\label{prop:cayley}
  Denote by \(\mathbf{U}(k,\bbC)\) the group of unitary \(k \times k\) matrices.
  \begin{enumerate}[label={\rm(\alph*)}]
  \item \label{item:cayley_iff}
  A frame \(Z = [X,Y]^\top\) is Lagrangian if and only if \(X - \iop Y\) is invertible and
  \begin{equation}\label{eq:cayley_def}
      U(Z) := (X+\iop Y)(X-\iop Y)^{-1}
  \end{equation}
  is unitary.
  \item \label{item:cayley_bij}
  Equation~\eqref{eq:cayley_def} induces a well-defined bijection \(U \colon \Lagrangian(k,\bbC) \to \mathbf{U}(k,\bbC)\), under which
  \begin{equation}\label{eq:cayley_values}
      U(\cG_0) = \idty, \qquad
      U(\cG_\infty) = -\idty.
  \end{equation}
  \item \label{item:cayley_intersection}
  For \(\cL_1, \cL_2 \in \Lagrangian(k,\bbC)\),
  \begin{equation}\label{eq:cayley_intersection}
      \dim(\cL_1 \cap \cL_2) = \dim\ker\big(U(\cL_1) - U(\cL_2)\big).
  \end{equation}
  In particular,
  \begin{gather}
      \dim(\cL \cap \cG_0) = \dim\ker\big(U(\cL) - \idty\big), \label{eq:cayley_G0}\\
      \dim(\cL \cap \cG_\infty) = \dim\ker\big(U(\cL) + \idty\big). \label{eq:cayley_Ginf}
  \end{gather}
  \end{enumerate}
\end{prop}

Part~\ref{item:cayley_bij} says that, unlike a frame, the unitary matrix \(U\) is uniquely determined by the Lagrangian subspace (and vice versa): the right-hand side of \eqref{eq:cayley_def} does not depend on the frame chosen.
Part~\ref{item:cayley_iff} says in particular that \(X + \epsilon Y\) is invertible at \(\epsilon = -\iop\); this extends to all but at most \(k\) values of \(\epsilon\).

\begin{prop}\label{lemma:invertible_lemma}
    If \(Z=[X, Y]^\top\) is a Lagrangian frame, then \(X+\epsilon Y\) is invertible for all but at most \(k\) values of \(\epsilon \in \mathbb{C}.\)
\end{prop}
\begin{proof}
The map \( \epsilon \mapsto \det(X+\epsilon Y)\) is a polynomial in \(\epsilon\) of degree at most \(k\). By Proposition~\ref{prop:cayley}.\ref{item:cayley_iff} it does not vanish at \(\epsilon = -\iop\), so it is not identically zero and hence has at most \(k\) roots.
\end{proof}

\subsection{Paths of Lagrangian Subspaces} \label{sec:lagrange_paths}

Consider a continuous path \(\cL: (0,1) \rightarrow \Lagrangian(k,\bbC) \), and suppose $Z(t) = [ X(t), Y(t)]^\top$ is a continuous frame for \(\cL(t)\).  A path is called smooth if there is a smooth choice of the frame.
For a smooth path, the \emph{crossing form} at $t=t_0$ is the quadratic form
$\mathfrak{q}=\mathfrak{q}_{t_0}$ on $\cL(t_0)$ given by
\begin{equation} \label{eq:crossingFormDef}
  \mathfrak{q}[v]
  := \langle \kappa, (X^*(t_0)\der{Y}(t_0) - Y^*(t_0)\der{X}(t_0))\kappa \rangle _{\cK},    
\end{equation}
where \(\kappa \in \cK \) is such that \(v = Z(t_0)\kappa\) and a dot denotes differentiation with respect to $t$.

An equivalent definition of \(\mathfrak{q}\) using paths is as follows. 
Consider $u,v\in \cL(t_0)$, and let $v(\cdot):(0,1) \to \bbC^k \oplus \bbC^k$ be a differentiable path satisfying $v(t) \in \cL(t)$ and $v(t_0) =v$.
Denoting $\der{v} := \der{v}(t_0)$ for its derivative at $t_0$, one has
 \begin{equation} \label{eq:crossing_form_deriv_def}
     \mathfrak{q}(u,v) := \frac{\rmd}{\rmd t} \omega(u,v(t))\Bigg|_{t=t_0}
     = \omega(u, \der{v}), \qquad
     \mathfrak{q}[v] = \mathfrak{q}(v,v) = \omega(v,\der{v}).
 \end{equation}
We refer the reader to \cite[Theorem~1.1]{RobSal_t93} and \cite[Theorem~2.1]{BerCoxLatSuk_jst26} for more equivalent definitions of the crossing form which, in particular, show that $\mathfrak{q}$ is independent of the choice of a differentiable frame (or differentiable path) for \(\cL(t)\).

We say that $\cL$ is non-decreasing (increasing) if the crossing form \(\mathfrak{q}_{t_0}\) on \(\cL(t_0)\) is non-negative (positive) at every \(t_0\). This corresponds to the Hermitian matrix \(q_{t_0} := X^*(t_0)\der{Y}(t_0) - Y^*(t_0)\der{X}(t_0)\) being non-negative definite (positive definite) at every \(t_0\).

It can be shown that if \(\cL\) is non-decreasing (increasing), then the eigenvalues of \(U(\cL(t))\) can be written as \(e^{\iop\theta_1(t)},\dots,e^{\iop\theta_k(t)}\) with each \(\theta_j\) continuous and non-decreasing (increasing); cf.\ \cite[Theorem~2.4.2]{Doll2023Spectral}.

\subsection{Properties of the Duistermaat Index} \label{sec:lagrange_props}

The following proposition says that an index satisfying  \eqref{eq:symplectic_invariance} and \eqref{eq:graph_index_prop}  also satisfies the cocycle property. Thus the index we have used matches the definition of the Duistermaat index given in  \cite[Theorem~1.1]{BerCoxLatSuk_cmb26} and therefore agrees with the original index from \cite{Dui_am76}; see also \cite{ZhoWuZhu_fmc18}.

\begin{prop} \label{lemma:cocycle_prop}
	If \(\Duistermaat\) satisfies \eqref{eq:symplectic_invariance} and \eqref{eq:graph_index_prop}, then it satisfies the cocycle property 
    \begin{equation} \label{eq:DuisterCocycle}
 \Duistermaat(\cL_1, \cL_2, \cL_3) - \Duistermaat(\cL_1, \cL_2, \cL_4) + \Duistermaat(\cL_1, \cL_3, \cL_4) - \Duistermaat(\cL_2, \cL_3, \cL_4) = 0    \end{equation}
    and the normalization
    \begin{equation} \label{eq:Dui_normalization}
    \Duistermaat(\cG_0, \cG_A, \cG_\infty) = \nneg(A), \qquad A \in \Hermitian(k).
    \end{equation}
\end{prop}
\begin{proof}
 Given \(A,B,C,D \in \Hermitian(k) \), a direct computation with \eqref{eq:graph_index_prop} yields
    \begin{equation}\Duistermaat(\cG_A, \cG_B, \cG_C) - \Duistermaat(\cG_A, \cG_B, \cG_D) + \Duistermaat(\cG_A, \cG_C, \cG_D) - \Duistermaat(\cG_B, \cG_C, \cG_D)=0,\end{equation}
    which establishes \eqref{eq:DuisterCocycle} in the case when every Lagrangian space in question is a graph. 
    
    Now, let $\cL_i$, $1 \le i \le 4$, be Lagrangian subspaces with corresponding frames $Z_i = [X_i, Y_i]^\top$. 
    We may apply Proposition~\ref{lemma:invertible_lemma} to choose $\epsilon \in \bbR$ so that
    \(X_i+\epsilon Y_i\) is invertible for all $1 \le i \le 4$. Then, using the symplectic matrix
    \begin{equation} \label{eq:S_epsilon}
    \mathsf{S}_{\epsilon}
    =\begin{bmatrix}
        \idty & \epsilon \idty \\ 0 & \idty
    \end{bmatrix}, \end{equation}
    we see that
    \( \mathsf{S}_{\epsilon} \cL_i 
    \)
        is a graph for all $1 \le i \le 4$. 
        Consequently, \eqref{eq:DuisterCocycle} follows by symplectic invariance of $\Duistermaat$.

    To prove \eqref{eq:Dui_normalization}, take $\epsilon>0$ small enough that $\idty+\epsilon A$ is positive definite. The symplectic matrix $\mathsf{S}_\epsilon$ fixes $\cG_0$ and maps $\cG_A$ and $\cG_\infty$ to the graphs $\cG_{A(\idty+\epsilon A)^{-1}}$ and $\cG_{\epsilon^{-1}\idty}$, respectively. The matrix $A(\idty+\epsilon A)^{-1}$ has the same number of negative eigenvalues as $A$, while $\epsilon^{-1}\idty$ and $\epsilon^{-1}\idty - A(\idty+\epsilon A)^{-1} = \epsilon^{-1}(\idty+\epsilon A)^{-1}$ are positive definite. Consequently, \eqref{eq:symplectic_invariance} and \eqref{eq:graph_index_prop} give $\Duistermaat(\cG_0, \cG_A, \cG_\infty) = \nneg(A)$.
\end{proof}

The Duistermaat index also satisfies the properties
\begin{equation}
  \label{eq:Dui_ABinf}
  \Duistermaat(\cG_A, \cG_B, \cG_\infty) = \nneg(B-A),
  \qquad \text{in particular} \qquad
  \Duistermaat(\cG_A, \cG_0, \cG_\infty) = \nneg(-A),
\end{equation}
and
    \begin{equation}
    \label{eq:Dui_cyclic_id}
    \Duistermaat(\cL_1, \cL_2, \cL_3) - \dim \cL_1 \cap \cL_3 = \Duistermaat(\cL_3, \cL_1, \cL_2) - \dim \cL_2 \cap \cL_3
    \end{equation}
where \eqref{eq:Dui_ABinf} is shown in  \cite[Theorem~3.5]{BerCoxLatSuk_jst26} and \eqref{eq:Dui_cyclic_id} is the cyclic identity \cite[Eq.~(3.8)]{BerCoxLatSuk_jst26}.

One can also relate the Duistermaat index to the arguments of the eigenvalues of the unitary operator $U(\cL)$:

\begin{lemma} \label{lemma:index_angles}
    Let $e^{\iop\alpha_1},\dots,e^{\iop\alpha_k}$ with $\alpha_j\in(-\pi,\pi]$ be the eigenvalues {\rm(}with multiplicity{\rm)} of $U = U(\cL)$, where $\cL\in\Lagrangian(k,\bbC)$. Then 
    \begin{equation} 
    \label{eq:index_angles}
    \Duistermaat(\cL,\cG_0,\cG_\infty) = \#\{j :  \alpha_j \in(0,\pi]\}.
    \end{equation}
   In particular, $\Duistermaat(\cG_\infty, \cG_0, \cG_\infty) = k$.
\end{lemma}

\begin{proof}
    If no $\alpha_j$ is equal to $\pi$, then  \eqref{eq:cayley_Ginf} implies that $\cL$ is a graph: $\cL=\cG_A$ for some $A\in\Hermitian(k)$. 
    Using the   frame given by $X = \tfrac12 (U+\idty)$, $Y = \tfrac{1}{2\iop} (U-\idty)$, we see that we can take $A = YX^{-1} = -\iop (U-\idty)(U+\idty)^{-1}$, which then has eigenvalues 
    \begin{equation}
      -\iop  \frac{e^{\iop \alpha_j} - 1}{e^{\iop \alpha_j} + 1}
      = \tan(\alpha_j/2).
    \end{equation}
   Applying \eqref{eq:Dui_ABinf} gives $\Duistermaat(\cG_A,\cG_0,\cG_\infty)=\nneg(-A)$, which is the number of $\alpha_j$ in $(0,\pi)$.
    For general $\cL$, consider the increasing path $\cL(t)$ with $U(\cL(t))=e^{\iop t}U(\cL)$. For small $t<0$, all angles of $\cL(t)$ are in $(-\pi,\pi)$, and those in $(0,\pi)$ come exactly from $\alpha_j\in(0,\pi]$. Sending $t\to0^-$ and applying left-continuity of the index in its first argument \cite[Theorem~3.2]{BerCoxLatSuk_jst26} concludes the proof of \eqref{eq:index_angles}. 

    Since $U(\cG_\infty) = -\idty$, $\alpha_j = \pi$ for all $j$ in the case $\cL=\cG_\infty$, so 
    $\Duistermaat(\cG_\infty, \cG_0,\cG_\infty) = k$ follows directly.
\end{proof}

Most importantly, for smooth and increasing paths, the Duistermaat index satisfies one-sided limit equations found in \cite[Theorem~3.2]{BerCoxLatSuk_jst26}. We restate one in particular that is essential to the proof of Theorem~\ref{thm:osc}:

\begin{theorem}\label{thm:BCLS_limits}
Suppose \(\cL:(0,1) \to \Lagrangian(k, \bbC)\) is a smooth increasing path and \(\cL_0:=\cL(t_0)\) for \( t_0 \in (0,1)\). For any \( \cL_2, \cL_3 \in \Lagrangian(k, \bbC)\), the function $t \mapsto \Duistermaat( \cL(t), \cL_2, \cL_3)$ is continuous from the left at $t_0$, and there is \(\epsilon>0\) such that 
    \begin{equation}
        \Duistermaat(\cL(t), \cL_2, \cL_3) = \Duistermaat(\cL_0, \cL_2, \cL_3)+  \dim \cL_2 \cap \cL_0 - \dim \cL_3 \cap \cL_0 
    \end{equation}
    for all \(t \in (t_0, t_0+\epsilon)\).
\end{theorem}

We close this section with a characterization of \(\Duistermaat(\cL_1,\cL_2,\cL_3)\) as a minimal Maslov index.
The Maslov index \(\operatorname{Mas}(\cL,\cM)\) of a non-decreasing path \(\cL\colon[0,1]\to\Lagrangian(k,\bbC)\) relative to \(\cM\in\Lagrangian(k,\bbC)\) counts, with multiplicity, the times \(\cL(t)\) intersects \(\cM\); an intersection at \(t=0\) is not counted, and one at \(t=1\) is counted if the path arrives at \(\cM\). More precisely, write the eigenvalues of \(W(t) := U(\cM)^*\,U\big(\cL(t)\big)\) as \(e^{\iop\theta_1(t)},\dots,e^{\iop\theta_k(t)}\) with each \(\theta_j\) continuous and non-decreasing. By \eqref{eq:cayley_intersection}, \(\dim\big(\cL(t)\cap\cM\big)\) is the number of \(j\) with \(e^{\iop\theta_j(t)}=1\), and we set
\begin{equation}\label{eq:Maslov_def}
  \operatorname{Mas}(\cL,\cM) := \sum_{j=1}^k \#\big\{m\in\bbZ : \theta_j(0) < 2\pi m \le \theta_j(1)\big\}.
\end{equation}
This is the convention of \cite[Definition~1.4]{HowLatSuk_jmaa17}; at the endpoints it is opposite to the convention of \cite{CapLeeMil_cpam94}.

\begin{prop} \label{prop:Dui_minMaslov}
  For all \(\cL_1, \cL_2, \cL_3 \in \Lagrangian(k,\bbC)\),
  \begin{equation}\label{eq:Dui_minMaslov}
    \Duistermaat(\cL_1,\cL_2,\cL_3)
    = \min\big\{\operatorname{Mas}(\cL,\cL_1) : \cL \text{ non-decreasing},\ \cL(0)=\cL_2,\ \cL(1)=\cL_3\big\}.
  \end{equation}
\end{prop}

Proposition~\ref{prop:Dui_minMaslov} follows from \cite[Theorem~1.6]{BerCoxLatSuk_cmb26}, which uses the convention of \cite{CapLeeMil_cpam94}, together with the cyclic identity \eqref{eq:Dui_cyclic_id}.
To compare with Figure~\ref{fig:dui_lines}, let \(k=1\). A line at angle \(\varphi\) has \(U = e^{2\iop\varphi}\), and a non-decreasing path is a line rotating counterclockwise, possibly pausing. The minimum in \eqref{eq:Dui_minMaslov} is attained by rotating \(\cL_2\) into \(\cL_3\) through an angle less than \(\pi\), or by not moving when \(\cL_2=\cL_3\).

\section{Basics of Cauchy Data Spaces} \label{sec:CDS_basics}

\subsection{Trace Operators and Green's Identity}
For subsets $\cU \subseteq \cW \subseteq \cV_N^+$, we denote by $\cP_{\cW,\cU}:\cK^\cW \to \cK^\cU$ the natural restriction operator
\begin{equation} \label{eq:calPdef}
    [\cP_{\cW,\cU}\psi]_n = \psi_n, \quad n \in \cU, \ \psi \in \cK^\cW,
\end{equation}
which means $j_{\cU,\cW} := \cP_{\cW,\cU}^* : \cK^\cU \to \cK^\cW$ is the inclusion operator that pads a vector with zeros:
\begin{equation} \label{eq:jdef}
    [j_{\cU,\cW}\psi]_n = \begin{cases}
        \psi_n & n \in \cU \\ 
        0 &  n \in \cW \setminus \cU.
    \end{cases}
\end{equation}
If $\cW = \cV$, we just write $\cP_\cU:= \cP_{\cV,\cU}$ and $j_\cU = j_{\cU,\cV}$. Recall from \eqref{eq:S_n def} that $S_n$ denotes the rectangular restriction of $H$ given by $S_n = \cP_{\Vup{n}} H j_{\cV_n}$.

We can characterize the Cauchy data spaces via suitable boundary traces. More precisely, let  \(\Gamma  : D(S_n^*)\rightarrow \cK \oplus \cK\) be defined by
\begin{equation} \label{eq:Gamma_def}
    \Gamma \psi 
    := \begin{bmatrix}
    \psi_n \\ B_{n\pa{n}} \psi_{\pa{n}} \end{bmatrix}.
\end{equation}
Note that $\Gamma$ depends on $n$, but will generally be clear from context.
For \(n \in \cV\), the Cauchy data space on the edge \((n, \pa{n})\) (defined in \eqref{eq:CDS_def}) can be written as 
\begin{equation}
    \cM_{n, \pa{n}}(\lambda) = \Gamma(\ker(S_n^*-\lambda)),
\end{equation} 
where we recall that \(S_n^*-\lambda\) is a convenient abbreviation for \(S_n^* - \lambda \cP_{\Vup{n}, \cV_n}\).   

\begin{example}
\label{ex:tree_8}
For the tree in Figure~\ref{fig:big_tree8},
\begin{equation} \label{eq:S5_tree8}
    S_5^* - \lambda = \begin{bmatrix}
Q_1 -\lambda\idty & 0 & B_{15} & 0 \\
0 & Q_2-\lambda\idty & B_{25} & 0\\
B_{15}^* & B_{25}^* & Q_5 -\lambda\idty & B_{57}
\end{bmatrix}.
\end{equation}
Here, \(D(S_5^*) = \cK^{\Vup{5}} \cong \cK^4\). For each $\psi = [\psi_1,\psi_2,\psi_5,\psi_7]^\top \in \ker(S_5^*-\lambda)$, one has $[\psi_5, B_{57}\psi_7]^\top \in \cM_{5,7}(\lambda)$.
\end{example}

\begin{lemma}[Green's Identity] \label{lemma:greens_id}
    Let \(\phi, \psi \in D(S_n^*)=\cK^{\Vup{n}}\). Then 
    \begin{equation}\label{eq:greens_id}
        \langle S_n^*\psi, \trunc{\phi} \rangle - \langle \trunc{\psi}, S_n^*\phi \rangle = 
        - \omega(\Gamma\psi, \Gamma\phi)
    \end{equation}
    where $\trunc{\psi}  := \cP_{\Vup{n},\cV_n} \psi$ and $\trunc{\phi} := \cP_{\Vup{n},\cV_n} \phi$ denote the restrictions of $\psi$ and $\phi$ to the space $\cK^{\cV_n}$.
\end{lemma}
\begin{proof}
    Let \(\psi, \phi \in \cK^{\Vup{n}}\) be given, and recall that $H_n$ denotes the restriction of $H$ to the subgraph $\cV_n$. The action of $S_n^*$ on a vector $\psi \in \cK^{\Vup{n}}$ can be expressed in terms of $H_n$ and the boundary term connecting to $\pa{n}$:
    \begin{align}
        [S_n^* \psi]_j = [H_n \trunc{\psi}]_j \  \text{ for } j \in \cV_n\setminus \set{n}, \qquad
        [S_n^* \psi]_n = [H_n \trunc{\psi}]_n + B_{n\pa{n}} \psi_{\pa{n}}.
    \end{align}
This gives
 \begin{align}
 \nonumber
     \langle S_n^*\psi, \trunc{\phi} \rangle - \langle \trunc{\psi}, S_n^*{\phi} \rangle 
     & = \langle H_n\trunc{\psi}, \trunc{\phi} \rangle + \langle B_{n \pa{n}} \psi_{\pa{n}}, \phi_n \rangle - \langle \trunc{\psi}, H_n\trunc{\phi} \rangle
     - \langle \psi_n, B_{n  \pa{n}}\phi_{\pa{n}} \rangle \\
     \nonumber
     & =  \langle B_{n \pa{n}} \psi_{\pa{n}}, \phi_n \rangle
     - \langle \psi_n, B_{n  \pa{n}}\phi_{\pa{n}} \rangle  \\
     & = -\omega(\Gamma\psi, \Gamma\phi),
 \end{align}
where we used $H_n= H_n^*$ in the second line.
\end{proof}

\subsection{Dimension Theorem} \label{ssec:dimension}
We next prove an important relationship between the multiplicities of \(\lambda\) in the spectra of \(H_n\) and \(\Hdn{n}\).
In contrast to the case of a path graph (cf.\ Section~\ref{sec:sturm}), on a general tree an eigenfunction need not be uniquely specified by its values at two adjacent vertices.
This yields a higher-dimensional solution space than one might expect. We will see shortly that the failure of unique continuation is quantified by \(\dim\ker(S_n-\lambda)\) and made precise in Theorem~\ref{thm:dimension_jump}.

The proof of Theorem~\ref{thm:dimension_jump} rests on the following lemma, which realizes each intersection \(\cM_{n, \pa{n}}(\lambda)\cap\cG_0\) and \(\cM_{n, \pa{n}}(\lambda)\cap\cG_\infty\) as the image of an eigenspace under a natural map.

\begin{lemma} \label{lemma:cauchy_slices}
Fix \(\lambda \in \bbC\).
\begin{enumerate}[label={\rm(\alph*)}]
    \item \label{item:GammaofJ}
    The map
    \begin{equation} \label{eq:Gammaj_map}
        \mu : \ker(H_n-\lambda) \to \cK\oplus\cK,
        \qquad \mu: \psi \mapsto \begin{bmatrix} \psi_n \\ 0 \end{bmatrix},
    \end{equation}
    has range \(\cM_{n, \pa{n}}(\lambda)\cap\cG_0\) and kernel \(\ker(S_n-\lambda)\).

    \item \label{item:GammaofJTilde} The map
    \begin{equation} \label{eq:Gammajtilde_map}
        \widetilde{\mu}:  \ker(\Hdn{n}-\lambda) \to \cK\oplus\cK,
        \qquad \widetilde{\mu}: z \mapsto \begin{bmatrix} 0 \\ -\sum_{w:\pa{w}=n} B_{nw}z_w \end{bmatrix},
    \end{equation}
    has range \(\cM_{n, \pa{n}}(\lambda)\cap\cG_\infty\) and kernel
    \begin{equation} \label{eq:Vminus_def}
        V^- := \set{ z \in \ker(\Hdn{n}-\lambda) : \sum_{w:\pa{w}=n} B_{nw}z_w = 0 }.
    \end{equation}
\end{enumerate}
\end{lemma}

\begin{proof}
We first claim that
\begin{equation} \label{eq:VtoS_n}
    \ker(S_n-\lambda) = \set{\psi \in \ker(H_n-\lambda) : \psi_n = 0}.
\end{equation}
Indeed, for \(\psi \in \cK^{\cV_n}\), a direct computation gives
\begin{align}
    [(S_n-\lambda)\psi]_m  &=  [(H_n-\lambda)\psi]_m, \qquad m \in \cV_n, \\
    \label{eq:SnlambdaAtHatn}
    [(S_n-\lambda)\psi]_{\pa{n}} & = B_{\pa{n}n}\psi_{n}.
\end{align}
Since $B_{\pa{n}n}$ is invertible, it follows that \((S_n-\lambda)\psi = 0\) if and only if \((H_n-\lambda)\psi = 0\) and \(\psi_n = 0\), and this establishes \eqref{eq:VtoS_n}.

\proofpart{item:GammaofJ}
Let $j = j_{\cV_n, \cV_n^+}: \cK^{\cV_n} \to \cK^{\cV_n^+}$ denote the embedding as in \eqref{eq:jdef}. Since  \( [(S_n^*-\lambda)j\psi]_m = [(H_n-\lambda)\psi]_m\) for all \(m \in \cV_n\),
\(j\) restricts to a bijection
\begin{equation}
    \ker(H_n - \lambda) \xrightarrow{} \set{\phi \in \ker(S_n^*-\lambda) : \phi_{\pa{n}} = 0}.
\end{equation}
Using \(\cM_{n, \pa{n}}(\lambda) = \Gamma(\ker(S_n^*-\lambda))\) and applying \(\Gamma\) to this bijection shows that \(\mu\) maps \(\ker(H_n-\lambda)\) onto \(\cM_{n, \pa{n}}(\lambda)\cap\cG_0\) (note that \(\Gamma\phi \in \cG_0\) if and only if \(\phi_{\pa{n}} = 0\) by invertibility of $B_{n\pa{n}}$).
Its kernel is \(\set{\psi \in \ker(H_n-\lambda) : \psi_n = 0} = \ker(S_n-\lambda)\) by \eqref{eq:VtoS_n}.

\proofpart{item:GammaofJTilde}
Let $\widetilde{j}: \cK^{\cV_n^-} \to \cK^{\cV_n^+}$ be given by
\begin{equation} \label{eq:jtilde_def}
        (\widetilde{j}z)_m = \begin{cases}
            z_m & m \in \Vdn{n}, \\
            0 & m = n, \\
            -B_{n\pa{n}}^{-1} \sum_{w:\pa{w}=n} B_{nw}z_w & m = \pa{n},
        \end{cases}
    \end{equation}
    which is constructed exactly so that $\widetilde{\mu}(z) = \Gamma(\widetilde{j}(z))$ for $z \in \ker(H_n^- - \lambda)$.
By construction, we have
\begin{equation} 
[(S_n^*-\lambda)\widetilde{j}z]_n = 0,\qquad [(S_n^*-\lambda)\widetilde{j}z]_m = [(\Hdn{n}-\lambda)z]_m \text{ for } m \in \Vdn{n}.
\end{equation}
Hence \(\widetilde{j}\) restricts to a bijection
\begin{equation}
    \ker(\Hdn{n}-\lambda) \xrightarrow{} \set{\phi \in \ker(S_n^*-\lambda) : \phi_n = 0}.
\end{equation}
Since \(\Gamma\phi \in \cG_\infty\) if and only if \(\phi_n = 0\), the map \( \widetilde{\mu}\) sends \(\ker(\Hdn{n}-\lambda)\) onto \(\cM_{n,\pa{n}}(\lambda)\cap\cG_\infty\); its kernel is \(V^-\), read off from \eqref{eq:Gammajtilde_map}.
\end{proof}

With the lemma in hand, we can now prove Theorem~\ref{thm:dimension_jump}.

\begin{proof}[Proof of Theorem~\ref{thm:dimension_jump}]
By Lemma~\ref{lemma:cauchy_slices} and the rank--nullity theorem applied to \(\mu\) (the map from Lemma~\ref{lemma:cauchy_slices}),
\begin{equation} \label{eq:dim_Hn_G0}
    \dim\ker(H_n-\lambda) = \dim(\cM_{n, \pa{n}}(\lambda)\cap\cG_0) + \dim\ker(S_n-\lambda),
\end{equation}
which is the claim for \(H_n\).
Similarly, for \(\Hdn{n}\), rank--nullity applied to \(\widetilde{\mu}\) gives
\begin{equation} \label{eq:dim_Hn-_Ginf_Vminus}
    \dim\ker(\Hdn{n}-\lambda) = \dim(\cM_{n, \pa{n}}(\lambda)\cap\cG_\infty) + \dim V^-.
\end{equation}
To identify \(\dim V^-\), we claim that the inclusion \(i := j_{\Vdn{n},\,\cV_n}\) restricts to an isomorphism \[V^- \xrightarrow{\ \ \   i|_{V^-} \ } \ker(S_n-\lambda).\]
Indeed, for \(z \in \cK^{\Vdn{n}}\) and \(\phi := i z\), one has
\begin{align}
    [(S_n-\lambda)\phi]_m &= [(\Hdn{n}-\lambda)z]_m, \qquad m \in \Vdn{n}, \\
    [(S_n-\lambda)\phi]_n &= \sum_{w:\pa{w}=n} B_{nw}z_w, \\
    [(S_n-\lambda)\phi]_{\pa{n}} &= 0,
\end{align}
so \(\phi \in \ker(S_n-\lambda)\) if and only if \(z \in V^-\), and by \eqref{eq:VtoS_n} every element of \(\ker(S_n-\lambda)\) arises in this way.
Hence \(\dim V^- = \dim\ker(S_n-\lambda)\), so \eqref{eq:dim_Hn-_Ginf_Vminus} becomes
\begin{equation} \label{eq:dim_Hn-_Ginf}
    \dim\ker(\Hdn{n}-\lambda) = \dim(\cM_{n, \pa{n}}(\lambda)\cap\cG_\infty) + \dim\ker(S_n-\lambda).
\end{equation}
Subtracting \eqref{eq:dim_Hn-_Ginf} from \eqref{eq:dim_Hn_G0} yields
\begin{equation}
    \dim\ker(H_n-\lambda) - \dim\ker(\Hdn{n}-\lambda) = \dim(\cM_{n, \pa{n}}(\lambda)\cap\cG_0) - \dim(\cM_{n, \pa{n}}(\lambda)\cap\cG_\infty),
\end{equation}
as desired.
\end{proof}

\begin{remark} \label{rem:inner}
    In light of this discussion, we define the set of \emph{inner values} by
    \begin{equation}
    \Sigma^{\inner}_{n,\pa{n}} := \set{\lambda \in \bbC: \ker(S_n -\lambda) \neq \set{0}},
    \end{equation}
    while  \(\ker(S_n-\lambda)\) will be called the space of \emph{inner solutions}. Notice that $\Sigma_{n,\pa{n}}^\inner \subseteq \bbR$ on account of \eqref{eq:VtoS_n}. 
   The reason for the terminology is that any $\psi \in \ker(S_n-\lambda)$ extends (by padding with zeros) to a solution of $H\psi = \lambda \psi$ that is supported entirely within $\Vdn{n}$. Thus, inner values produce solutions that are supported inside a union of subtrees that is invisible to the remainder of the full tree.
 In other literature, the rectangular matrix pencil \(S_n - \lambda j\) is said to be rank-deficient at
    \(\lambda \in \Sigma^{\inner}_{n,\pa{n}}\) \cite{BOLEY1987207}, and the inner values are sometimes called the (generalized) eigenvalues
    of the pencil \cite{WriTre_imajna02}.
\end{remark}

\section{Properties of Cauchy Data Spaces} \label{sec:CDS_properties}
In this section, we prove Theorem~\ref{thm:properties_CDS}. We first show that the Cauchy data spaces comprise a smooth (even analytic) vector bundle.

\begin{prop} \label{prop:analytic_vec_bundle}
For all $n$,
the disjoint union \begin{equation}
    \cM_{n, \pa{n}} := \bigsqcup_{\lambda \in \bbC} \{\lambda\} \times \cM_{n, \pa{n}}(\lambda)
\end{equation}forms an analytic rank-$k$ vector bundle over $\bbC$.
\end{prop}

We will use the following perspective to prove Proposition~\ref{prop:analytic_vec_bundle}. 
Define the subspace $\Ein{n}(\lambda)$ as the set of solutions in $\ker(S_n^* - \lambda )$ with zero Cauchy data:
\begin{equation} \label{eq:Ein_def}
    \Ein{n}(\lambda) := \{ \psi \in \ker(S_n^* - \lambda ) : \Gamma \psi = 0 \}.
\end{equation}
By a slight abuse of notation, we also call \(\Ein{n}(\lambda)\) the set of inner solutions, as justified by the next lemma (recall that inner solutions are defined to be elements of $\ker(S_n-\lambda)$ and hence belong to $D(S_n) \neq D(S_n^*)$).

\begin{lemma}
\label{lem:dimensionEinner}
    With $j = j_{\cV_n, \Vup{n}}$, we have $\Ein{n}(\lambda) = j\ker(S_n - \lambda)$.
    In particular, \begin{equation} \dim(\Ein{n}(\lambda)) = \dim(\ker(S_n - \lambda)).
    \end{equation} 
\end{lemma}

\begin{proof}
Let \(\psi \in \ker(S_n -\lambda)\) be given.
As before,  \eqref{eq:SnlambdaAtHatn} implies $\psi_n =0$, so we have 
\begin{equation}
    [(S_n-\lambda)\psi]_i = [(S_n^*-\lambda)j \psi ]_i \qquad \forall i \in \cV_n
\end{equation}
which gives \(j \psi  \in \ker(S_n^* -\lambda)\) .
Since $(j\psi)_m  = 0$ for $m=n,\pa{n}$, it follows that $j\psi \in \Ein{n}(\lambda)$.
On the other hand, if $\phi \in \Ein{n}(\lambda)$, then similar computations show $\trunc{\phi} \in \ker(S_n-\lambda)$ and $j\trunc{\phi} = \phi$, so $\phi \in j \ker(S_n-\lambda)$.
Thus, $j$ gives an isomorphism from $\ker(S_n-\lambda)$ onto $\Ein{n}(\lambda)$.
\end{proof}

The following lemma will be useful.
\begin{lemma} \label{lemma:sing_subspaces_orthog}
For any $\lambda, \eta \in \bbC$ with $\lambda \neq \eta$,  $\ker(S_n^* - \lambda )$ is orthogonal to $\Ein{n}(\eta)$.
In particular, we have $\Ein{n}(\lambda) \perp \Ein{n}(\eta)$ whenever $\lambda \neq \eta$, so there are at most finitely many $\lambda$ for which $\Ein{n}(\lambda)\neq \{0\}$.
\end{lemma}

\begin{proof}
Let $\psi \in \ker(S_n^* - \lambda )$ and $\phi \in \Ein{n}(\eta)$ be given and nonzero (since the orthogonality is trivial if either vector vanishes).
By definition, $\phi \in \Ein{n}(\eta)$ means that $(S_n^* - \eta)\phi = 0$ and $\Gamma\phi = 0$, so $\phi_n = \phi_{\pa{n}} = 0$. In particular, $\phi$ is nonzero only on the subgraph $\Vdn{n}$. Let \(\psi_-\) and \(\phi_-\) be the natural restrictions of $\psi$ and $\phi$ to \(\cK^{\Vdn{n}} = D(\Hdn{n})\), and note that \(\phi_-\) is an eigenvector of $\Hdn{n}$ with eigenvalue $\eta$ (note also that this forces $\eta$ to be real since $\Hdn{n}$ is self-adjoint and $\phi \neq 0$). Since $\phi$ vanishes at $n$ and $\pa{n}$, the inner product remains the same after restricting: \(\langle \psi, \phi \rangle_{\cK^{\Vup{n}}} = \langle \psi_-, \phi_- \rangle_{\cK^{\Vdn{n}}}\).  

We will evaluate the inner product $\langle(\Hdn{n} - \lambda )\psi_-, \phi_- \rangle$ in two ways.
First, using the defining equation for $\psi$, we find that \begin{equation} 
[(\Hdn{n} - \lambda )\psi_-]_m 
=
\begin{cases} -B_{mn}\psi_n & \pa{m} = n \\
0 & \text{otherwise.}
\end{cases}
\end{equation} 
Therefore, we can rewrite the inner product as:
\begin{align}\nonumber
    \langle(\Hdn{n} - \lambda )\psi_-, \phi_-\rangle 
    = \sum_{m: \pa{m} = n} \langle -B_{mn}{\psi_n}, {\phi_m} \rangle 
    &= -\left\langle {\psi_n}, \sum_{  \pa{m}=n} B_{nm} {\phi_m} \right\rangle \\
    & = 0,
\end{align}
where the last equality follows from $\phi \in \Ein{n}(\eta)$, which gives $\sum_{m: \pa{m}=n} B_{nm}\phi_m = 0$. 

On the other hand, since $\phi_-$ is an eigenvector of the Hermitian matrix $\Hdn{n}$ with eigenvalue $\eta$, one has
\begin{align}
    \langle(\Hdn{n} - \lambda )\psi_-, \phi_- \rangle 
    & = (\eta - \bar{\lambda})\langle\psi_-, \phi_-\rangle.
\end{align}
Equating the two results gives $(\eta - \bar{\lambda})\langle\psi_-, \phi_-\rangle = 0$. Since $\eta$ is real and $\lambda \neq \eta$, the factor $(\eta - \bar{\lambda})$ is nonzero. Therefore, we must have $\langle\psi, \phi\rangle = 0$, concluding the proof of $\ker(S_n^* - \lambda ) \perp \Ein{n}(\eta)$.

The remaining statements follow directly, since $\Ein{n}(\lambda)  \subseteq \ker(S_n^*-\lambda)$ and $D(S_n^*)$ is finite-dimensional.
\end{proof}

We are now ready to prove analyticity of the Cauchy data spaces in $\lambda$.

\begin{proof}[Proof of Proposition~\ref{prop:analytic_vec_bundle}]
Let $n$ be given, let
\begin{equation}
    \Etot{n} = \bigoplus_{\lambda \in \bbC} \Ein{n}(\lambda)
\end{equation} be the total space of inner solutions, and let $P:D(S_n^*) \to D(S_n^*)$ be the orthogonal projection onto $\Etot{n}$. For each $\lambda$, define the regular part of the kernel, \(\Kreg{n}(\lambda)\), as the subspace of vectors in $\ker(S_n^* - \lambda )$ that are orthogonal to this total subspace:
\begin{equation} 
\label{eq:KregToKerSn*}
    \Kreg{n}(\lambda) := \{\psi \in \ker(S_n^* - \lambda ) : P\psi = 0\}.
\end{equation}
By construction, $\Kreg{n}(\lambda)$ is orthogonal to $\Etot{n}$ and thus to $\Ein{n}(\lambda)$.  By Lemma~\ref{lemma:sing_subspaces_orthog}, any vector $\psi \in \ker(S_n^* - \lambda )$ is automatically orthogonal to all $\Ein{n}(\tilde\lambda)$ for which $\tilde\lambda \neq \lambda$. As a result, for a vector $\psi \in \ker(S_n^* - \lambda )$, the condition $P\psi = 0$ is equivalent to the simpler condition that $\psi$ is orthogonal to $\Ein{n}(\lambda)$. This gives a simpler characterization of the regular kernel:
\begin{equation}\label{eq:Kreg_def2}
    \Kreg{n}(\lambda) = \{\psi \in \ker(S_n^* - \lambda ) : \psi \perp \Ein{n}(\lambda)\}.
\end{equation}
This shows $\Kreg{n}(\lambda)$ is the orthogonal complement of $\Ein{n}(\lambda)$ within $\ker(S_n^* - \lambda )$. By definition, \(\ker(\Gamma |_{\ker(S_n^*-\lambda)})=\Ein{n}(\lambda)\). Therefore, the map $\Gamma$ is an isomorphism from $\Kreg{n}(\lambda)$ onto its image, $\cM_{n,\pa{n}}(\lambda)$, so $\dim(\cM_{n,\pa{n}}(\lambda)) = \dim(\Kreg{n}(\lambda))$. We now prove this dimension is constant.

By \eqref{eq:Kreg_def2}, we have
\begin{equation} \label{eq:dimOfKreg}
    \dim(\Kreg{n}(\lambda)) = \dim(\ker(S_n^* - \lambda)) - \dim(\Ein{n}(\lambda)).
\end{equation}
The dimension of $\ker(S_n^* - \lambda)$ can be found by using the rank-nullity theorem, $\Ran(S_n^*-\lambda) = \ker(S_n-\bar\lambda)^\perp$, the equality $\dim\ker(S_n-\bar\lambda) = \dim\ker(S_n-\lambda)$ (both sides vanish unless $\lambda \in \bbR$, by \eqref{eq:VtoS_n}), and Lemma~\ref{lem:dimensionEinner} to deduce
\begin{align}
\nonumber
    \dim(\ker(S_n^* - \lambda)) 
    &= \dim(\cK^{\Vup{n}}) -  \rank(S_n^*-\lambda) \\
    \nonumber
    &=  \dim(\cK^{\Vup{n}}) - [ \dim(\cK^{\cV_n}) - \dim \ker(S_n-\bar\lambda)]\\
    \nonumber
    &= (|\cV_n|+1)k - [|\cV_n|k - \dim (\Ein{n}(\lambda))] \\
    &= k + \dim(\Ein{n}(\lambda)).
\end{align}

Substituting this into \eqref{eq:dimOfKreg} yields
\begin{equation}
    \dim(\Kreg{n}(\lambda)) 
    = (k + \dim(\Ein{n}(\lambda))) - \dim(\Ein{n}(\lambda)) 
    = k.
\end{equation}
The dimension of $\cM_{n,\pa{n}}(\lambda)$ is thus constant and equal to $k$.

By \eqref{eq:KregToKerSn*}, $\Kreg{n}(\lambda)$ is the kernel of the operator  \begin{equation}\psi \mapsto \begin{bmatrix}
    (S_n^* - \lambda)\psi \\  P\psi \end{bmatrix} \in \cK^{\cV_n} \oplus \cK^{\Vup{n}}.\end{equation}
This family is analytic in $\lambda$. Since we have proven that its kernel, $\Kreg{n}(\lambda)$, has a constant dimension $k$, it follows from standard results in analytic perturbation theory  that the family of subspaces $\lambda \mapsto \Kreg{n}(\lambda)$ constitutes an analytic vector bundle (see, for example, the proof of \cite[Theorem~5.4]{ZaiKreKucPan_umn75} and Lemma~3 in Section~5.1.1 of \cite{Baumgartel_PertTheory}). Since $\cM_{n, \pa{n}} = \{(\lambda, \Gamma \psi) : \psi\in \Kreg{n}(\lambda)\}$, analyticity of $\cM_{n, \pa{n}}$ follows.
\end{proof}

We now have what we need to prove Theorem~\ref{thm:properties_CDS}.

\begin{proof}[Proof of Theorem~\ref{thm:properties_CDS}]
    \proofpart{item:CDS_smooth} This is taken care of by Proposition~\ref{prop:analytic_vec_bundle}.

    \proofpart{item:CDS_Lagrangian}
    Suppose \(\psi, \phi\in \ker(S_n^*-\lambda)\), and write $\trunc{\psi}$ and $\trunc{\phi}$ for their restrictions to $\cK^{\cV_n}$ as usual. Substituting \(S_n^*\psi=\lambda \trunc{\psi}\) and \(S_n^*\phi=\lambda \trunc{\phi}\) into Green's identity \eqref{eq:greens_id}, we obtain 
    \begin{equation} 
        -\omega(\Gamma\psi, \Gamma\phi) = \langle S_n^{*}\psi, \trunc{\phi} \rangle - \langle \trunc{\psi}, S_n^{*}\phi \rangle
        = (\bar\lambda - \lambda) \langle \trunc{\psi}, \trunc{\phi} \rangle,
    \end{equation}
    which vanishes for real \(\lambda\). Since \(\cM_{n,\pa{n}}(\lambda)\) is also \(k\)-dimensional (by Proposition~\ref{prop:analytic_vec_bundle}), it is Lagrangian.

\proofpart{item:CDS_increasing}
    Fix \(\lambda_0 \in \bbR\) and let \(\mathfrak{q}\) be the crossing form of the path \(\cM_{n,\pa{n}}(\lambda)\) at \(\lambda_0\), which is defined since the path is smooth and Lagrangian by parts~\ref{item:CDS_smooth} and~\ref{item:CDS_Lagrangian}. Given \(v \in \cM_{n,\pa{n}}(\lambda_0)\), let \(\psi_{\reg} \in \Kreg{n}(\lambda_0)\) be the unique solution with \(\Gamma\psi_{\reg} = v\). We claim that
    \begin{equation} \label{eq:crossing_form_norm}
        \mathfrak{q}[v] = \|\trunc{\psi}_{\reg}\|^2,
    \end{equation}
    where \(\trunc{\psi}_{\reg}\) is the restriction of \(\psi_{\reg}\) to \(\cK^{\cV_n}\). This formula is adapted from \cite[Corollary~4.3]{BerCoxLatSuk_jst26}.

    To show \eqref{eq:crossing_form_norm}, let \(v(\lambda) \in \cM_{n,\pa{n}}(\lambda)\) be a smooth path with \(v(\lambda_0)=v\), and let \(\psi(\lambda) \in \Kreg{n}(\lambda)\) be the corresponding path of solutions with \(\Gamma\psi(\lambda) = v(\lambda)\). It is well defined and smooth since \(\Gamma\) is an isomorphism from \(\Kreg{n}(\lambda)\) to \(\cM_{n,\pa{n}}(\lambda)\), and \(\psi(\lambda_0)=\psi_{\reg}\). Recalling that \(S_n^*-\lambda\) abbreviates \(S_n^*-\lambda\cP_{\Vup{n},\cV_n}\), we differentiate \((S_n^*-\lambda)\psi(\lambda)=0\) at \(\lambda=\lambda_0\) to get
    \begin{equation} \label{eq:Sn*derivative}
        S_n^*\der{\psi} = \lambda_0 \trunc{\der{\psi}} + \trunc{\psi}_{\reg}.
    \end{equation}
    By \eqref{eq:crossing_form_deriv_def}, Green's identity \eqref{eq:greens_id}, \(S_n^*\psi_{\reg} = \lambda_0\trunc{\psi}_{\reg}\) and \eqref{eq:Sn*derivative},
    \begin{align}
        \nonumber
        -\mathfrak{q}[v] = -\omega(\Gamma\psi_{\reg}, \Gamma\der{\psi})
        &= \langle S_n^*\psi_{\reg}, \trunc{\der{\psi}} \rangle - \langle \trunc{\psi}_{\reg}, S_n^*\der{\psi} \rangle \\
        &= \langle \lambda_0\trunc{\psi}_{\reg}, \trunc{\der{\psi}} \rangle - \langle \trunc{\psi}_{\reg}, \lambda_0\trunc{\der{\psi}} + \trunc{\psi}_{\reg} \rangle
        = -\|\trunc{\psi}_{\reg}\|^2,
        \label{eq:crossing_form_comp}
    \end{align}
    which proves \eqref{eq:crossing_form_norm}.

    It remains to show that \(\mathfrak{q}[v]=0\) only for \(v=0\). If \(\trunc{\psi}_{\reg}=0\), then the equation \((S_n^*-\lambda_0)\psi_{\reg}=0\) at the vertex \(n\) reduces to \(B_{n\pa{n}}(\psi_{\reg})_{\pa{n}}=0\). Since \(B_{n\pa{n}}\) is invertible, \(\psi_{\reg}=0\) and hence \(v=\Gamma\psi_{\reg}=0\).
Thus the crossing form is positive definite, so $\cM_{n, \pa{n}}(\lambda)$ is an increasing path of Lagrangian subspaces.
\medskip

    \proofpart{item:CDS_Herm_graph}  
    We first show that 
    \begin{equation} \label{eq:beta_def}
        \beta_{n,\pa{n}} := \{ \lambda \in \bbR : \cM_{n, \pa{n}}(\lambda) \text{ is not the graph of a Hermitian matrix} \}
     \end{equation}
    is a finite set. Since \(\cM_{n, \pa{n}}(\lambda)\) is a Lagrangian subspace of $\cK \oplus \cK$, we have \(\lambda \in \beta_{n,\pa{n}}\) if and only if \(\cM_{n, \pa{n}}(\lambda)\cap \cG_{\infty} \neq \set{0}\).
    By \eqref{eq:dim_Hn-_Minf+Sn},
    \begin{equation} \label{eq:Minf_le_kerHn-}
        \dim \big(\cM_{n, \pa{n}}(\lambda)\cap \cG_{\infty}\big)
        = \dim \ker(\Hdn{n} -\lambda) - \dim \ker(S_n-\lambda)
        \le \dim \ker(\Hdn{n} -\lambda),
    \end{equation}
    so every \(\lambda \in \beta_{n,\pa{n}}\) satisfies \(\dim\ker(\Hdn{n} -\lambda) \ge 1\), whence
    \begin{equation} \label{eq:beta_in_spec}
        \beta_{n,\pa{n}} \subseteq \spectrum(\Hdn{n}).
    \end{equation}
    Since \(\Hdn{n}\) acts on a finite-dimensional space, its spectrum is finite, and hence so is \(\beta_{n,\pa{n}}\).

    Consider $\lambda \in \bbC \setminus \spectrum H_n^-$. To verify the explicit formula for the matrix $M_{n,\pa{n}}(\lambda)$ for which \(\cM_{n,\pa{n}}(\lambda) = \cG_{M_{n,\pa{n}}(\lambda)}\), split
    $\Vup{n} = \Vdn{n} \cup \set{n} \cup \set{\pa{n}}$ and write
    \begin{equation}
        \bb : \cK \to \cK^{\Vdn{n}}, \qquad
        (\bb x)_w = \begin{cases} B_{wn}\,x & \pa{w} = n, \\ 0 & \text{otherwise}, \end{cases}
    \end{equation}
    so that $\bb^{*}\varphi = \sum_{w:\pa{w} = n} B_{nw}\varphi_w$.  In this splitting,
    \begin{equation} \label{eq:Sblock}
        S_n^{*}-\lambda \;=\;
        \begin{bmatrix}
            \Hdn{n} - \lambda\idty & \bb & 0 \\[2pt]
            \bb^{*} & Q_n - \lambda\idty & B_{n\pa{n}}
        \end{bmatrix} .
    \end{equation}
    The zero in the upper right corner is the main location at which the tree structure enters the discussion:
    $\pa{n}$ is adjacent to $n$ alone among the vertices of $\Vup{n}$, so the
    equations at the vertices within $\Vdn{n}$ do not involve $\psi_{\pa{n}}$.
    
    Let $\psi = (\psi_-,\, \psi_n,\, \psi_{\pa{n}})^\top \in \ker(S_n^* - \lambda)$ be given and set $x := \psi_n$.  Assume
    $\lambda \notin \spectrum(\Hdn{n})$.  The first block row of \eqref{eq:Sblock}
    gives $\psi_- = -(\Hdn{n}-\lambda\idty)^{-1}\bb\,x$, and substituting this into
    the second block row and solving for $\psi_{\pa{n}}$, which is possible because
    $B_{n\pa{n}}$ is invertible, yields
    \begin{equation} \label{eq:kernel}
        \ker(S_n^{*}-\lambda) \;=\;
        \set{
        \begin{bmatrix}
            -(\Hdn{n}-\lambda\idty)^{-1}\bb\, x \\[2pt]
            x \\[2pt]
            -B_{n\pa{n}}^{-1}\Big( (Q_n - \lambda\idty) - \bb^{*}(\Hdn{n}-\lambda\idty)^{-1}\bb \Big) x
        \end{bmatrix}
        : x \in \cK } .
    \end{equation}
    Applying $\Gamma$ gives
    \begin{equation} \label{eq:CDSclosed}
        \cM_{n,\pa{n}}(\lambda) \;=\;
        \set{
        \begin{bmatrix}
            x \\[2pt]
            \big(\lambda\idty - Q_n + \bb^{*}(\Hdn{n}-\lambda\idty)^{-1}\bb\big)x
        \end{bmatrix}
        : x \in \cK } ,
    \end{equation}
    so $\cM_{n,\pa{n}}(\lambda)$ is the graph of
    \begin{equation} 
        M_{n,\pa{n}}(\lambda) \;=\; \lambda\idty - Q_n + \bb^{*}\big(\Hdn{n}-\lambda\idty\big)^{-1}\bb .
    \end{equation}
    For $\lambda \in \bbR \setminus \spectrum(\Hdn{n})$ the right-hand side is Hermitian,
    since $Q_n$ and $H_n^-$ are Hermitian.
\end{proof}

\begin{remark}
    The solution \(\psi_{\reg}\) in the proof of part~\ref{item:CDS_increasing} is also the minimal-norm solution of \(\Gamma \psi=v\) in $\ker(S_n^* - \lambda)$. Indeed, if $\Gamma\psi = v$ with $\psi \in\ker(S_n^* - \lambda)$, then writing $\psi = \psi_{{\reg}} + \psi_{\sing}$ with $\psi_{\sing} \in \Ein{n}(\lambda)$ yields $\|\psi\|^2 = \|\psi_{{\reg}}\|^2 + \|\psi_{\sing}\|^2 \geq \|\psi_{{\reg}}\|^2$ by orthogonality.
\end{remark}

\begin{lemma} \label{item:DtN_minus_inf}
For every $n \in \cV$ and every \(c \in \bbR \), there exists
    $\lambda_n^- = \lambda_n^-(c)$ such that for all $\lambda < \lambda_n^-$,
    $\cM_{n, \pa{n}}(\lambda)$ is a graph of a Hermitian matrix
    $M_{n,\pa{n}}(\lambda) < c\idty$. In particular,
    \begin{equation}
      \label{eq:Dui_neg}
      \Duistermaat\big(\cM_{n, \pa{n}}(\lambda), \cG_0, \cG_\infty\big) = 0
    \end{equation} for all sufficiently negative $\lambda \in \bbR$.
\end{lemma}

\begin{proof} 
         Recall from Theorem~\ref{thm:properties_CDS} that for any $\lambda \notin \spectrum \Hdn{n}$, $\cM_{n, \pa{n}}(\lambda)$ is the graph of
     \begin{equation} 
        M_{n,\pa{n}}(\lambda) \;=\; \lambda\idty - Q_n + \bb^{*}\big(\Hdn{n}-\lambda\idty\big)^{-1}\bb ,
    \end{equation}
  where the term involving the resolvent is absent whenever \(n\) is a leaf vertex. Thus, $M_{n,\pa{n}}(\lambda) = \lambda\idty - Q_n + O(\lvert\lambda\rvert^{-1})$ as \(\lambda \to -\infty\),
 so for any given $c$, there exists $\lambda_n^-(c)$ such that $M_{n,\pa{n}}(\lambda)$ is well-defined and $M_{n,\pa{n}}(\lambda) < c\,\idty$ whenever $\lambda < \lambda_n^-(c)$.
    Choosing any \(c<0\) and using \eqref{eq:Dui_ABinf}, we see
     \begin{equation}
         \Duistermaat(\cM_{n, \pa{n}}(\lambda), \cG_0, \cG_{\infty})= \nneg\big(0-M_{n, \pa{n}}(\lambda)\big) = 0
     \end{equation}
     for $\lambda < \lambda_n^-(c)$,
     as desired.
\end{proof}

\section{Oscillation in Space and Energy} \label{sec:main}

We now prove our main theorem.

\begin{proof}[Proof of Theorem~\ref{thm:osc}]
We first show that every term in \eqref{eq:osc} is a difference of two eigenvalue counts: for all $n \in \cV$ and $\lambda \in \bbR$,
\begin{equation} \label{eq:DuiTelescope}
    \Duistermaat\big(\cM_{n,\pa{n}}(\lambda), \cG_0,\cG_\infty\big)
     = \nneg(H_n - \lambda) - \nneg(\Hdn{n} - \lambda),
\end{equation}
where the last term vanishes whenever $n$ is a leaf.
Both sides are integer-valued, and both vanish when $\lambda$ is sufficiently negative: this can be seen directly for the right-hand side and by Lemma~\ref{item:DtN_minus_inf} for the left-hand side. The right-hand side is continuous from the left by definition of $\nneg$, while the left-hand side is continuous from the left by \cite[Theorem~3.2]{BerCoxLatSuk_jst26}, since $\cM_{n,\pa{n}}(\lambda)$ is smooth and increasing by Theorem~\ref{thm:properties_CDS}.
It remains to compare the jumps, that is, the changes from $\lambda$ to $\lambda+\epsilon$ for small $\epsilon>0$.
The right-hand side changes by $\dim\ker(H_n-\lambda) - \dim\ker(\Hdn{n}-\lambda)$.
By Theorem~\ref{thm:BCLS_limits}, the left-hand side changes by $\dim\big(\cM_{n,\pa{n}}(\lambda)\cap\cG_0\big) - \dim\big(\cM_{n,\pa{n}}(\lambda)\cap\cG_\infty\big)$, which is the same number by Theorem~\ref{thm:dimension_jump}. This proves \eqref{eq:DuiTelescope}.

Removing $n$ from $\cV_n$ produces disjoint subtrees, one for each child $w$ of $n$, so $\Hdn{n}$ is the direct sum of the corresponding $H_w$ and
\begin{equation} \label{eq:Hdn_children}
    \nneg(\Hdn{n}-\lambda) = \sum_{w:\pa{w}=n} \nneg(H_w-\lambda).
\end{equation}
Every vertex other than the root $N$ is a child of exactly one vertex. Therefore, summing \eqref{eq:DuiTelescope} over $n \in \cV$ leads to a telescoping sum in which all terms cancel except for $\nneg(H_N-\lambda) = \nneg(H-\lambda)$, which gives \eqref{eq:osc}.
\end{proof}

We now prove Corollary~\ref{cor:specflow}.

\begin{proof}[Proof of Corollary~\ref{cor:specflow}]
For every \(\lambda \in \bbR\), \eqref{eq:cayley_G0} and Theorem~\ref{thm:dimension_jump} give
\begin{equation}\label{eq:specflow_pointwise}
  \dim\ker\big(U^\lambda-\idty\big) = \dim\big(\cM_{n,\pa{n}}(\lambda)\cap\cG_0\big) = \dim\ker(H_n-\lambda) - \dim\ker(S_n-\lambda).
\end{equation}
Both terms on the right vanish for \(\lambda \notin \spectrum H_n\), so each sum in \eqref{eq:Sf_def} and \eqref{eq:specflow_count} has finitely many nonzero terms. Summing \eqref{eq:specflow_pointwise} over \(\lambda < \hat\lambda\) gives \eqref{eq:specflow_count}.

For the direction of motion, let \(Z(\lambda) = [X(\lambda),Y(\lambda)]^\top\) be a smooth frame for \(\cM_{n,\pa{n}}(\lambda)\), which exists by Theorem~\ref{thm:properties_CDS}.\ref{item:CDS_smooth}, and write \(A = X+\iop Y\) and \(B = X - \iop Y\), so that \(U^\lambda = AB^{-1}\). Since \(Z\) is Lagrangian, \(X^*Y = Y^*X\), which yields \(A^*A = B^*B\). Using this identity, we obtain
\begin{align}
  \frac{1}{\iop}\,(U^\lambda)^*\der{U}^\lambda
  &= \frac{1}{\iop}\,\big(B^{-*}A^*\big)\big(\der{A}B^{-1} - AB^{-1}\der{B}B^{-1}\big) \nonumber \\
  &= \frac{1}{\iop}\,B^{-*}\big(A^*\der{A} - B^*\der{B}\big)B^{-1}
  = 2\,B^{-*}\big(X^*\der{Y} - Y^*\der{X}\big)B^{-1}. \label{eq:U_speed}
\end{align}
The middle factor on the right is the matrix of the crossing form \eqref{eq:crossingFormDef}, which is positive definite by Theorem~\ref{thm:properties_CDS}.\ref{item:CDS_increasing}, so the left-hand side of \eqref{eq:U_speed} is positive definite. By first-order perturbation theory (see, e.g., \cite[Theorem~II.5.4]{Kato_perturbation}), the eigenvalues of \(U^\lambda\) therefore move counterclockwise with positive speed as \(\lambda\) increases.  In particular, every eigenvalue that reaches \(1\) passes through it in the positive direction, so the spectral flow through \(1\) is the number of such passages counted with multiplicity, which is the right-hand side of \eqref{eq:Sf_def}. The flow over the open half-line \((-\infty,\hat\lambda)\) is well defined because passages through \(1\) occur only at the finitely many points of \(\spectrum H_n\).
\end{proof}

\section{An Example}
\label{sec:computation}

We now discuss an example to illustrate the construction of Cauchy data spaces and to demonstrate how one can apply our methods to compute the Duistermaat index $\Duistermaat(\cM_{n, \pa{n}}(\lambda), \cG_0, \cG_\infty)$ at a specific value of \(\lambda\). We also include a visualization of some properties established in Theorem~\ref{thm:dimension_jump} and Theorem~\ref{thm:properties_CDS}.

\begin{example} \label{ex:21_example}

\begin{figure}[t]
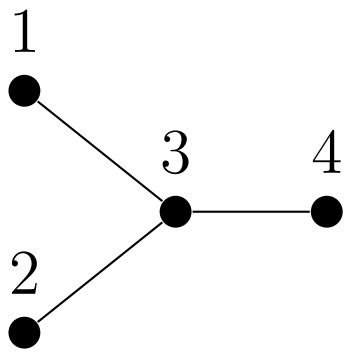

\drawGraph
{1/0/.8,              
2/0/-.8,3/1/0,4/2/0}      
{1/3/,2/3/, 3/4/}                  
\caption{A 2-1 tree, corresponding to the discussion in Example~\ref{ex:21_example}. Note that \(\pa{1}  = \pa{2}  = 3\) and \(\pa{3} = 4\).}
\label{fig:2-1_tree}
\end{figure}

Consider the tree with four vertices shown in Figure~\ref{fig:2-1_tree}.
A Jacobi matrix on this tree has a block matrix representation
\begin{equation}
    H_4= \begin{bmatrix}
        Q_1 & 0 & B_{13} & 0 \\
        0 & Q_2 & B_{23} & 0 \\
        B_{13}^* & B_{23}^* & Q_3 & B_{34} \\
        0& 0 & B_{34}^* & Q_4
    \end{bmatrix}.
\end{equation}
For all \(n\), define the potential and hopping terms by
\begin{equation} Q_n = Q := \begin{bmatrix}
        2 &  1/2 \\ 1/2 & 2
    \end{bmatrix}
    \qquad B_{n\pa{n}} = B := \begin{bmatrix}
        -1 & 0 \\ 0 & -1
    \end{bmatrix}.
    \end{equation}
Since $Q_n \equiv Q$ and $B_{n \pa{n}} \equiv B$, we drop the subscripts in the remainder of this example.
The matrix \(H_4\) has eigenvalues
\begin{equation}
\begin{aligned}
    \spectrum H_4 
    &= 
    \frac{1}{2} \set{3-2 \sqrt{3}, 5 - 2 \sqrt{3}, 3, 5, 3+2 \sqrt{3}, 5 + 2 \sqrt{3}} \\
    & \approx \set{-0.23, 0.77, 1.5, 2.5, 3.23, 4.23},
    \end{aligned}
\end{equation}
each with multiplicity one except \(\lambda=3/2 \) and \(\lambda = 5/2 \), which are doubly degenerate. For later reference, we note in particular that a direct inspection of the list of eigenvalues yields
\begin{equation} \label{eq:21tree:eigcounts}
    \nneg(H_4- \idty) = \nneg(H_4 - \tfrac32 \idty) = 2.
\end{equation}

For each \(n\in \cV\), we will build the Cauchy data space from \(\ker(S_n^*-\lambda)\), then find bases that can be used to construct frames. For $\lambda \in \bbR \setminus \spectrum \Hdn{n}$, we can form the  Hermitian matrix \(M_{n,\pa{n}}(\lambda) \) as in \eqref{eq:Mclosed} to calculate the Duistermaat index related to each space. For the exceptional values of $\lambda$, we will need to work directly with a frame.

For the tree in this example,
\begin{equation} 
    S_4^* - \lambda = \begin{bmatrix}
        Q - \lambda\idty & 0 & B & 0 & 0 \\
        0 & Q - \lambda\idty & B & 0 & 0 \\
        B^* & B^* & Q - \lambda\idty & B & 0 \\
        0& 0 & B^* & Q - \lambda\idty & B
    \end{bmatrix},
\end{equation}
where the $B$ in row $4$ column $5$ is the hopping term corresponding to the fictitious vertex $\pa{4}$.

We first consider $\lambda = 1$.
For the leaves ($n=1,2$), the sum in \eqref{eq:CDS_second_form} is empty, which gives
\begin{equation}
\begin{aligned}
    \cM_{1,3}(\lambda)= \cM_{2,3}(\lambda)
    = \cG_{M_{1,3}(\lambda)} = \cG_{M_{2,3}(\lambda)},
    \\ 
    M_{1,3}(\lambda) 
    = M_{2,3}(\lambda) 
    = \lambda\idty  - Q
    = -\begin{bmatrix}
        1 & 1/2 \\ 1/2 &  1 
    \end{bmatrix}.
    \end{aligned}
\end{equation}
By \eqref{eq:Dui_ABinf}, we obtain
\begin{equation} \label{eq:21treeLambda1Dui13}
      \Duistermaat\big(\cM_{1, 3}(\lambda), \cG_0, \cG_\infty\big) = \Duistermaat\big(\cM_{2, 3}(\lambda), \cG_0, \cG_\infty\big)= \nneg\left(\begin{bmatrix}
         1 & 1/2 \\ 
         1/2 & 1 
    \end{bmatrix}\right) = 0.
\end{equation}

For the other vertices in the tree, we see from direct computations that $\ker(S_4^* - \lambda)$ is spanned by
\begin{equation}
\begin{aligned}
    \psi^{(1)}
    &= \begin{bmatrix}
        80 ,8 , 80,8,84,48 , -52,74,-99,0
    \end{bmatrix}^\top, \\  
    \psi^{(2)}
    &= \begin{bmatrix}
        8, 80,8 ,80 ,48, 84, 74, -52 , 0 ,-99
    \end{bmatrix}^\top.
    \end{aligned}
\end{equation}
Furthermore, $\ker(S_3^* - \lambda)$ is also two-dimensional and spanned by the restrictions $\cP_{\Vup{4}, \Vup{3}}\psi^{(j)}$. 
Thus, we can find a basis for each Cauchy data space $\cM_{n, \pa{n}}(\lambda)$ by applying the appropriate boundary operator.
One sees that $1 \notin \spectrum \Hdn{n}$ for $n = 3,4$, so each Cauchy data space can be written as the graph of $M_{n, \pa{n}}(\lambda)$ as defined by \eqref{eq:Mclosed}, leading to
\begin{equation}
\begin{aligned}
    \cM_{3,4}(\lambda)
    &=\vspan\set{\begin{bmatrix}
        84\\48\\52\\-74
    \end{bmatrix},\begin{bmatrix}
        48\\84\\-74\\52
    \end{bmatrix}},
    \qquad 
    M_{3,4}(\lambda)
    = \frac{1}{6} \begin{bmatrix}
        10 & -11 \\[1mm]
        -11 & 10
    \end{bmatrix}, \\[2mm]
    \cM_{4,\pa{4}}(\lambda) 
    &= \vspan\set{\begin{bmatrix}
        -52\\74\\99\\0
    \end{bmatrix},\begin{bmatrix}
        74\\-52\\0\\99
    \end{bmatrix}},
    \qquad
    M_{4,\pa{4}}(\lambda) 
    = \frac{1}{14}\begin{bmatrix}
        26 & 37 \\[1mm]
        37 & 26
    \end{bmatrix}.
\end{aligned}
\end{equation}
Putting this together with \eqref{eq:Dui_ABinf} as above (and using $\nneg(cA) = \nneg(A)$ whenever $c>0$) gives
\begin{equation} \label{eq:21treeLambda1Dui34}
\begin{aligned}
        \Duistermaat\big(\cM_{3, 4}(\lambda), \cG_0, \cG_\infty\big) &= \nneg\left(\begin{bmatrix}
         -10 & 11 \\ 11 & -10
    \end{bmatrix}\right) = 1, \\
    \Duistermaat\big(\cM_{4, \pa{4}}(\lambda), \cG_0, \cG_\infty\big) &= \nneg\left(\begin{bmatrix}
         -26 & -37 \\ 
         -37 & -26 
    \end{bmatrix}\right) = 1.
\end{aligned}
\end{equation}
Combining \eqref{eq:21treeLambda1Dui13}
with \eqref{eq:21treeLambda1Dui34} yields
\begin{equation}
    \sum_{i\in \cV_4} \Duistermaat\big(\cM_{i, \pa{i}}(\lambda), \cG_0, \cG_\infty\big) = 2 
\end{equation}
for $\lambda = 1$, in accord with \eqref{eq:21tree:eigcounts}.

Choosing \(3/2 \) or \( 5/2\) for the spectral parameter gives a more difficult computation, as these are the eigenvalues of \(Q\) and the Cauchy data spaces are no longer always graphs.
Take $\eta = 3/2$. Starting with the leaves as before, we get
\begin{equation}
\begin{aligned}
    \cM_{1,3}(\eta)
    = \cM_{2,3}(\eta)
    = \cG_{M_{1,3}(\eta)} = \cG_{M_{2,3}(\eta)},
    \\ 
    M_{1,3}(\eta) 
    = M_{2,3}(\eta) 
    = \eta\idty  - Q
    = -\begin{bmatrix}
       1/2 & 1/2 \\ 1/2 & 1/2 
    \end{bmatrix}.
    \end{aligned}
\end{equation}
Since the matrix $M_{1,3}(\eta)$ above has eigenvalues $\{0,-1\}$, \eqref{eq:Dui_ABinf} yields
\begin{equation}
    \Duistermaat(\cM_{1,3}(\eta), \cG_0, \cG_{\infty}) = \Duistermaat(\cM_{2,3}(\eta), \cG_0, \cG_{\infty}) =0. \label{eq:ex1.5,13}
\end{equation}
Next, we find that \(\ker(S_4^* - \eta)\)  is spanned by
\begin{equation}
\begin{aligned} 
  \psi^{(1)}
  & = \begin{bmatrix}
            1 , -1 , -1 , 1 ,0,0,0,0,0,0
        \end{bmatrix}^\top, \\ 
\psi^{(2)}
& = \begin{bmatrix}
            1 , -1 , 0,0,0,0,-1,1,0,0
        \end{bmatrix}^\top, \\
\psi^{(3)} 
&= \begin{bmatrix}
            -\frac12,-\frac12 , -1 ,0 , -\frac12, -\frac12, 1, 0, 1, 1
        \end{bmatrix}^\top.
        \end{aligned}
\end{equation}
Here we see the inner solution $\psi^{(1)}$, which corresponds to a nontrivial element in $\ker(S_4 - \eta)$.
Applying the boundary maps, we obtain spanning sets for $\cM_{3,4}$ and $\cM_{4 , \pa{4}}$
\begin{align}
    \cM_{3,4}(\eta) =\vspan\set{ \begin{bmatrix}
        0\\0\\0\\0
    \end{bmatrix}, \begin{bmatrix}
        0\\0\\1\\-1
    \end{bmatrix}, \begin{bmatrix}
        -1/2 \\ -1/2 \\ -1 \\ 0
    \end{bmatrix}} &= \vspan \set{\begin{bmatrix}
        0\\0\\1\\-1
    \end{bmatrix}, \begin{bmatrix}
        -1/2 \\ -1/2 \\ -1 \\ 0
    \end{bmatrix}},
    \\
    \cM_{4,\pa{4}}(\eta) =\vspan\set{\begin{bmatrix}
        0\\0\\0\\0
    \end{bmatrix}, \begin{bmatrix}
        -1\\1\\0\\0
    \end{bmatrix}, \begin{bmatrix}
        1\\0\\ -1 \\ -1
    \end{bmatrix}} &= \vspan \set{\begin{bmatrix}
        -1\\1\\0\\0
    \end{bmatrix}, \begin{bmatrix}
        1\\0\\ -1 \\ -1
    \end{bmatrix}}.
\end{align}
Although $\eta = 3/2 \in \spectrum \Hdn{4}$, we nevertheless see that $\cM_{4,\pa{4}}(\eta)$ can be written as the graph of 
\begin{equation}
    M_{4, \pa{4}}(\eta) = - \begin{bmatrix}
        1 & 1 \\ 1 & 1
    \end{bmatrix},
\end{equation}
so applying \eqref{eq:Dui_ABinf} as above gives
\begin{align}
      &\Duistermaat(\cM_{4,\pa{4}}(\eta), \cG_0, \cG_{\infty})=0. \label{eq:ex1.5,45}
\end{align}
In particular, we see that the Cauchy data space can sometimes still be a graph, even when the spectral parameter lies in $\spectrum \Hdn{n}$ and the Schur complement formula \eqref{eq:Mclosed} does not apply.

However, \(\cM_{3,4}(\eta)\) cannot be written as a graph since it contains the vector $[0,0,1,-1]^\top$. We adjust the space using $\mathsf{S}_\epsilon$ from \eqref{eq:S_epsilon} with \(\epsilon > 0\):
\begin{equation}
\mathsf{S}_{\epsilon} \cM_{3,4}(\eta)
= \vspan \set{\begin{bmatrix}
        \epsilon \\ -\epsilon \\1\\-1
    \end{bmatrix}, \begin{bmatrix}
        -1/2 - \epsilon \\ -1/2 \\ -1 \\ 0
    \end{bmatrix}}
,
\end{equation}
which we see is the graph of the matrix
\begin{equation}\label{eq:M34_eps}
    M_{3,4}(\eta,\epsilon)
    :=
    \begin{bmatrix}
        1 & - 1 \\ -1 & 0
    \end{bmatrix}
    \begin{bmatrix}
        \epsilon & - \tfrac12 - \epsilon \\ -\epsilon & - \tfrac12
    \end{bmatrix}^{-1}
    = \frac{-1}{\epsilon + \epsilon^2}
    \begin{bmatrix}
        -\tfrac12-\epsilon
        & \tfrac12 \\
        \tfrac12 & -\tfrac12 -\epsilon
    \end{bmatrix},
\end{equation}
which has eigenvalues
\begin{equation}
    \spectrum M_{3,4}(\eta,\epsilon)
    = \set{\frac{1}{1+\epsilon},  \frac{1}{\epsilon}}.
\end{equation}
We may then apply symplectic invariance together with \eqref{eq:graph_index_prop} to get
\begin{align} \nonumber
\Duistermaat(\cM_{3,4}(\eta), \cG_0, \cG_{\infty}) 
& =    \Duistermaat(\cG_{M_{3,4}(\eta,\epsilon)}, \cG_0, \cG_{ \epsilon^{-1}\idty}) \\
\nonumber
&    = \nneg\big( 0 - M_{3,4}(\eta,\epsilon)\big) - \nneg\big(\epsilon^{-1}\idty - M_{3,4}(\eta,\epsilon)\big) + \nneg(\epsilon^{-1}\idty) \\
\label{eq:ex1.5,34}
&    = 2.
\end{align}
Finally, we can combine each of the index calculations from \eqref{eq:ex1.5,13}, \eqref{eq:ex1.5,45}, and \eqref{eq:ex1.5,34}:
\begin{equation}
    \sum_{i\in \cV_4} \Duistermaat(\cM_{i,\pa{i}}(\eta),\cG_0, \cG_{\infty}) = 2,
\end{equation}
which matches \eqref{eq:21tree:eigcounts}.

Figure~\ref{fig:staircase_trees} repeats this bookkeeping for every \(\lambda\) at once.
As $\lambda$ increases across each of the double eigenvalues \( 3/2\) and \(5/2\) of \(H_4\), each leaf edge gains a dot, the edge \((3,4)\) loses one and the stub gains one, so the total rises by two.
At the four eigenvalues \(3/2 \pm \sqrt{2}\) and \(5/2 \pm \sqrt{2}\) of \(\Hdn{4} = H_3\) there are no inner solutions, so by Theorem~\ref{thm:dimension_jump} both \(\cM_{4,\pa{4}}(\lambda) \cap \cG_\infty\) and \(\cM_{3,4}(\lambda) \cap \cG_0\) are one-dimensional; this is the dot passing from the stub to the edge \((3,4)\).

\begin{figure}[t]
\centering
\includegraphics[width=\textwidth]{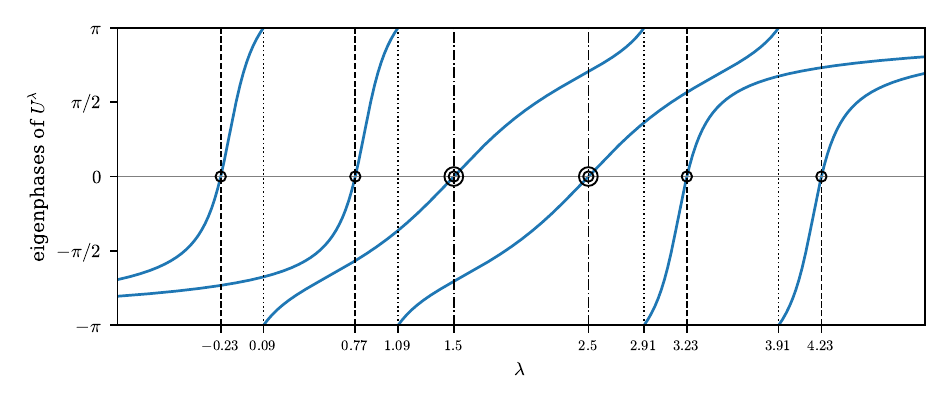}
\caption{Eigenphases of \(U^\lambda = U\big(\cM_{4,\pa{4}}(\lambda)\big)\) for the 2-1 tree of Example~\ref{ex:21_example}. By \eqref{eq:cayley_G0} and \eqref{eq:cayley_Ginf}, an eigenphase \(0\) corresponds to an intersection of \(\cM_{4,\pa{4}}(\lambda)\) with \(\cG_0\), and an eigenphase \(\pm\pi\) to an intersection with \(\cG_\infty\). Rings on the axis mark the eigenvalues of \(H_4\), one ring for each unit of multiplicity; vertical lines are as in Figure~\ref{fig:staircase_trees}. At the double eigenvalues \(3/2\) and \(5/2\) of \(H_4\), which are also eigenvalues of \(\Hdn{4}\), only one eigenphase passes through \(0\) and none reaches \(\pm\pi\), making the spectral flow miss the extra multiplicity due to an inner solution.}
\label{fig:Spec_flow_12}
\end{figure}

Figure~\ref{fig:Spec_flow_12} shows the same example from the point of view of Corollary~\ref{cor:specflow}, with the vertex \(n=4\) fixed and \(\lambda\) varying.
At \(\lambda = 3/2\) and \(\lambda = 5/2\) the spectral flow misses one unit of \(\nneg(H_4-\lambda)\); it comes from the inner solution, which is antisymmetric on the two leaves and vanishes at the vertices \(3\) and \(4\), and is the term \(\dim\ker(S_4-\lambda) = 1\) in \eqref{eq:specflow_count}.
For the same reason, no eigenvalue of \(U^\lambda\) passes through \(-1\) there, although \(3/2\) and \(5/2\) are eigenvalues of \(\Hdn{4}\): by Theorem~\ref{thm:dimension_jump}, \(\dim\big(\cM_{4,\pa{4}}(\lambda)\cap\cG_\infty\big) = \dim\ker(\Hdn{4}-\lambda) - \dim\ker(S_4-\lambda) = 0\).
\end{example}

\appendix

\section{Path Graphs and Gap Labelling} \label{sec:path_gap}

On a path graph, the Cauchy data spaces are propagated by transfer matrices.
In this appendix we use this fact to recover two known types of results from Theorem~\ref{thm:osc}: Sturm's oscillation theorem for the scalar case ($k=1$), and the gap labelling theorem for ergodic block Jacobi operators on a strip.

\subsection{Transfer matrices and Sturm oscillation} \label{sec:sturm}

Let $\cT$ be the path graph $1 \sim 2 \sim \cdots \sim N$, so that $\cV_n = \set{1,\ldots,n}$ and $\pa{n} = n+1$ for each $n$.
A vector $(\psi_j)_{j \in \Vup{n}}$ satisfying \eqref{eq:Hn_lambda} at every $j \in \cV_n$ is determined by $\psi_1$ alone. Evaluating the eigenvalue equation at $n=1$ determines $\psi_2$ from $\psi_1$:
\begin{equation}
    Q_1 \psi_1 + B_{12} \psi_2 = \lambda \psi_1 \implies 
    \psi_2 = B_{12}^{-1}(\lambda - Q_1)\psi_1.
\end{equation}
The equation evaluated at $n\geq 2$ determines $\psi_{n+1}$ from $\psi_{n-1}$ and $\psi_n$ thereafter. Indeed, writing $B_n := B_{n-1,n}$ for $2 \le n \le N+1$ and evaluating the difference equation at $2 \le n \le N$ gives
\begin{equation}
    B_{n}^* \psi_{n-1} + Q_n \psi_n + B_{n+1} \psi_{n+1}  = \lambda \psi_n
    \implies
    \psi_{n+1} = B_{n+1}^{-1}((\lambda\idty - Q_n)\psi_n - B_n^* \psi_{n-1}).
\end{equation}
At the level of Cauchy data spaces, we see that 
\begin{align}
    \begin{bmatrix}
        \psi_n \\
        B_{n+1}\psi_{n+1}
    \end{bmatrix}
     = 
    \begin{bmatrix}
        \psi_n \\ 
        (\lambda\idty  - Q_n)\psi_n - B_n^* \psi_{n-1}
    \end{bmatrix}
    & =
     \begin{bmatrix}
        0 & B_n^{-1} \\ -B_n^* & (\lambda-Q_n)B_n^{-1}
    \end{bmatrix} \begin{bmatrix}
        \psi_{n-1} \\ B_n \psi_n
    \end{bmatrix} 
    \nonumber \\
    &=: \tau_n(\lambda) \begin{bmatrix}
        \psi_{n-1} \\ B_n \psi_n
    \end{bmatrix} . \label{eq:transfer_matrix}
\end{align}
Thus, there is a linear transformation $\tau_n(\lambda)$ that maps $\cM_{n-1,n}(\lambda)$ to $\cM_{n,n+1}(\lambda)$. A direct computation  shows that $\tau_n(\lambda)$ is symplectic when $\lambda \in \bbR$.

Now let $k=1$, and suppose the hopping terms satisfy $B_{n,n+1} <0$ for $1 \le n < N$, as well as $B_{N \pa{N}} < 0$ for the stub.
Fix $\lambda \in \bbR$ and let $\psi = (\psi_n)_{n=1}^{N+1}$ be the nontrivial solution of \eqref{eq:Hn_lambda} at the vertices $1, \ldots, N$ satisfying $\psi_1=1$.
By the discussion above, the solution space on each $\Vup{n}$ is one-dimensional and spanned by $\psi|_{\Vup{n}}$, so each Cauchy data space is the line
\begin{equation} \label{eq:CDS_path}
    \cM_{n,n+1}(\lambda)
    = \operatorname{span}\set{\begin{bmatrix} \psi_n \\ B_{n,n+1}\psi_{n+1}\end{bmatrix}}.
\end{equation}
Since the hopping terms are invertible, $\psi$ cannot vanish at two consecutive vertices, so the projective slope
\begin{equation} m_n := \frac{B_{n,n+1}\psi_{n+1}}{\psi_n} \in \bbR \cup \set{\infty}\end{equation} is well defined, with $m_n = \infty$ if and only if $\psi_n=0$.
If $\psi_n \neq 0$, then \eqref{eq:CDS_path} is the graph of the $1 \times 1$ Hermitian matrix $m_n$, and \eqref{eq:Dui_ABinf} gives the value $\nneg(0-m_n) = \nneg(-m_n)$, which is one if and only if $m_n>0$.
If $\psi_n = 0$, then $\psi_{n+1} \neq 0$ and $\cM_{n,n+1}(\lambda) = \cG_\infty$, and Lemma~\ref{lemma:index_angles} with $k=1$ gives the value $1$.
 Since the hopping terms are negative, we can summarize this as
 \begin{equation} \label{eq:sturm_summand}
     \Duistermaat(\cM_{n, \pa{n}}(\lambda), \cG_0, \cG_\infty) = 
     \begin{cases}
         1 & \psi_n = 0 \text{ or } \psi_n\psi_{n+1} < 0,\\
         0 & \text{otherwise.}
     \end{cases}
 \end{equation}
Consequently, we see that the right-hand side of \eqref{eq:sturm_summand} equals $1$ exactly when $\psi$ has a generalized zero on the edge $(n,n+1)$: a zero at $n$ counts only on the outgoing edge (in particular, a zero at $N+1$ does not contribute). Summing over $n$, Theorem~\ref{thm:osc} reads
\begin{equation} \label{eq:sturm_count}
    \nneg(H-\lambda)
    = \#\set{1 \le n \le N : \psi_n \psi_{n+1} < 0}
    + \#\set{1 \le n \le N : \psi_n = 0}.
\end{equation}
That is, $\nneg(H-\lambda)$ is the number of generalized zeros of $\psi$, which is Sturm's oscillation theorem for Jacobi matrices; cf.\ \cite[Section~2]{Simon2005Osc}.

\subsection{Gap Labelling on a Strip} \label{sec:gap_labelling}

In this section, we explain how our oscillation theorem can be used to reproduce the gap-labelling theorem for operators on strips as in \cite{LiWu2025MathZ}. In fact, we give a small generalization: the hopping term is constant in \cite{LiWu2025MathZ}, while the methods of our work enable us to treat variable hopping terms. The case $k=1$ was treated in \cite{DamFilZha2023JST}; see also \cite{BanSof2026JLMS} for a gap labelling result on a family of decorated graphs.

Let $\Omega$ be a compact metric space, $T:\Omega \to \Omega$ a homeomorphism, and $\mu$ a $T$-ergodic  Borel probability measure, which we always assume satisfies $\supp \mu = \Omega$. The \emph{Schwartzman group} (named for \cite{Schwarzmann1957Annals}) $\mathfrak{A} = \mathfrak{A}(\Omega,T,\mu)$ associated to the dynamical system $(\Omega,T,\mu)$ can be defined in a few equivalent ways, for instance, through the average rotation of elements of $H^1(X)$, where $X$ is the suspension of the underlying dynamical system \cite{DamFil2023Gap}.
For our purposes, the following description of $\mathfrak{A}$ through the average winding of circle-valued functions is convenient (compare \cite[Theorem~B]{Packer1986JFA}).
Consider pairs of continuous functions $\zeta:\Omega \to \bbS^1:=\{z \in \bbC : |z|=1\}$ and $h:\Omega \to \bbR$ such that
\begin{equation} \label{eq:winding_pair}
    \zeta(T\omega) = e^{2\pi\iop h(\omega)} \zeta(\omega) \qquad \text{for all } \omega \in \Omega.
\end{equation}
In other words, $2\pi h(\omega)$ is a continuous choice of the angle by which $\zeta$ rotates when $\omega$ moves to $T\omega$. 
Then, the Schwartzman group is given by
\begin{equation} \label{eq:Schwartzman_def}
    \mathfrak{A}(\Omega,T,\mu) = \set{\int_\Omega \! h \, \rmd\mu : \zeta \in C(\Omega,\bbS^1) \text{ and } h \in C(\Omega,\bbR) \text{ satisfy \eqref{eq:winding_pair}}}.
\end{equation}
This can be seen to be a group by noticing that if $(\zeta_i, h_i)$ satisfy \eqref{eq:winding_pair}, then so does $(\zeta,h) = (\zeta_1\zeta_2, h_1 + h_2)$. Fixing $n \in \bbZ$, the pair $(\zeta,h) \equiv (1,n)$ shows that $\bbZ \subseteq \mathfrak{A}$.
For a nontrivial example, if $\Omega = \bbT:= \bbR/\bbZ$, $T:\omega \mapsto \omega+\alpha$ with $\alpha$ irrational, and $\mu$ is the normalized Haar measure on $\bbT$, then $\mathfrak{A} = \bbZ + \alpha \bbZ$, where the nontrivial generator $\alpha$ is produced by $(\zeta(\omega),h(\omega)) \equiv (e^{2\pi i \omega}, \alpha)$. 
Further examples of the Schwartzman group and its calculus can be found, e.g., in \cite{DEF2023JST, DamFil2023Gap}. 

Let us now introduce the ergodic operators considered here. Given continuous functions $B: \Omega \to \GL(k,\bbC)$ and $Q:\Omega \to \Hermitian(k)$, we can associate to each $\omega \in \Omega$ the operator $H_\omega:\ell^2(\bbZ,\bbC^k) \to \ell^2(\bbZ, \bbC^k) $ given by
\begin{equation} \label{eq:Homega_def}
    [H_\omega u]_n= B(T^{n}\omega)^* u_{n-1} + Q(T^n\omega)u_n + B(T^{n+1}\omega)u_{n+1}.
\end{equation} 
Write $\tau_n(\omega,\lambda)$ for the transfer matrices associated to $H_\omega$ as in \eqref{eq:transfer_matrix}, with $B_n=B(T^n\omega)$ and $Q_n=Q(T^n\omega)$. In particular, note that $\tau_n(\omega,\lambda) = \tau_0(T^n\omega,\lambda)$.

Under the assumptions above, there is a compact set $\Sigma \subseteq \bbR$ such that
\begin{equation} \label{eq:as_spectrum}
    \Sigma = \spectrum H_\omega
\end{equation}
for $\mu$-a.e.\ $\omega$.
In the current setting, the set $\Sigma$ also has a topological characterization. The assumption $\supp \mu  = \Omega$ implies (e.g.\ by the Birkhoff ergodic theorem applied to characteristic functions of open sets) that the $T$-orbit of $\omega$ is dense in $\Omega$ for $\mu$-a.e.\ $\omega \in \Omega$. A repetition of the strong operator convergence argument from \cite[Theorem~4.9.1]{DamanikFillman_1dSchroedI} for the case at hand shows that $\spectrum H_\omega \subseteq \Sigma$ for every $\omega\in\Omega$ and that $\Sigma$ coincides with the spectrum of any $H_{\omega'}$ for which the $T$-orbit of $\omega'$ is dense.

We next define and collect some important statements about the \emph{integrated density of states} (IDS) of the operator family $\{H_\omega\}$. We are not aware of a reference collecting these facts in exactly this level of generality, but they follow by the same arguments used in the scalar Schr\"odinger operator case after minor modifications; compare \cite[Section~4.3]{DamanikFillman_1dSchroedI}.
The IDS  is the function $\mathcal{N}:\bbR \to [0,1]$ given by
\begin{equation} \label{eq:IDS:weakConv}
    \frac{1}{Nk} n_-(H_{\omega,N} - \lambda) \to \mathcal{N}(\lambda) \text{ for all } \lambda \in \bbR, \quad \mu\text{-a.e.\ } \omega \in \Omega,
\end{equation}
where $H_{\omega,N}$ denotes the restriction of $H_\omega$ to $[0,N-1]$.
From the definition, we see that $\mathcal{N}(\lambda) \in [0,1]$ for all $\lambda \in \bbR$. Furthermore,  $\mathcal{N}$ is constant on each spectral gap, that is, on each connected component of $\bbR\setminus\Sigma$.

The constant value assumed by $k\mathcal{N}$ on a spectral gap is called the \emph{label} of the gap. The gap labelling theorem below says that the labels necessarily belong to the Schwartzman group of the underlying dynamical system.

\begin{theorem}[Gap-labelling for block Jacobi matrices] \label{thm:gap_labelling}
    Assume $(\Omega,T,\mu)$ is ergodic with $\supp \mu =\Omega$ and that $B,Q$ are continuous. For any $\lambda \in \bbR \setminus \Sigma$, we have 
    \begin{equation} \label{eq:gap_label}
        k\mathcal{N}(\lambda) 
        \in \mathfrak{A}(\Omega, T, \mu) \cap [0,k],
    \end{equation}
    where $\mathfrak{A}(\Omega,T,\mu)$ denotes the Schwartzman group of $(\Omega,T,\mu)$.
\end{theorem}

We first establish a few helpful facts that will be used in the proof.
The first one is the existence of suitable equivariant maps into the Lagrangian Grassmannian, that is, continuous maps $\Lambda^\pm:\Omega \to \Lagrangian(k,\bbC)$ satisfying the  relation $\tau_0(\omega,\lambda) \Lambda^\pm(\omega) = \Lambda^\pm(T\omega)$. 
The main gap labelling theorem is then proved by showing that for either of these sections, one has
\begin{equation}
    k\mathcal{N}(\lambda) = \int_\Omega \! \Duistermaat(\Lambda^\pm(\omega), \cG_0, \cG_\infty)\, \rmd \mu(\omega)
\end{equation}
and that the right-hand side belongs to the Schwartzman group.

If $B$ is constant, the existence of $\Lambda^\pm$ follows from the theorem of Haro and Puig \cite[Theorem~2.1]{HaroPuig2013}, who extended Johnson's characterization of the resolvent set via uniform hyperbolicity \cite{Johnson1986JDE} to block operators. The next lemma extends the portion of their result that we need to incorporate variable hopping terms. Abusing notation somewhat, we will write $H_\omega$ for the operator on $\cK^\bbZ$ that is defined on arbitrary (not necessarily square-summable) sequences by \eqref{eq:Homega_def}. We will say that $\psi$ is a solution of the difference equation $H_\omega \psi = \lambda \psi$ whenever we want to emphasize that $\psi$ may not be square-summable.

\begin{lemma} \label{lemma:invariant_section}
    Let $\lambda\in\bbR\setminus\Sigma$, and let $\Lambda^\pm(\omega)\subset\cK\oplus\cK$ be the space of Cauchy data $[\psi_{-1},B(\omega)\psi_0]^\top$ corresponding to solutions of the difference equation $H_\omega\psi=\lambda\psi$ that are square summable at $\pm\infty$. Then $\Lambda^\pm(\omega)$ are Lagrangian, depend continuously on $\omega\in\Omega$, and satisfy  $\tau_0(\omega,\lambda) \Lambda^\pm(\omega)
    = \Lambda^\pm(T\omega)$.
\end{lemma}

\begin{proof}
Assume $\psi$ is a solution of the difference equation $H_\omega\psi = \lambda \psi$ that is square-summable at $\pm \infty$, and write $S$ for the shift $[S\psi]_n = \psi_{n+1}$. On one hand, we have $H_{T\omega} S\psi = \lambda S \psi$, while on the other
\[\tau_0(\omega,\lambda)
\begin{bmatrix}
    \psi_{-1} \\ B_{0}(\omega) \psi_0
\end{bmatrix}
=
\begin{bmatrix}
    \psi_0 \\ B_1(\omega) \psi_1
\end{bmatrix}=
\begin{bmatrix}
    [S\psi]_{-1} \\ B_0(T\omega) [S\psi]_0
\end{bmatrix}.
\]
This proves $\tau_0(\omega,\lambda) \Lambda^\pm(\omega) \subseteq \Lambda^\pm(T\omega)$. Since $\tau_0(\omega,\lambda)$ is invertible, the same argument with $S^{-1}$ gives the reverse inclusion.

    Since the transfer matrices are symplectic, the symplectic form \eqref{eq:sym_form_def} of the Cauchy data of two solutions has the same value on every edge. If both solutions are square summable at $+\infty$, or both at $-\infty$, taking a suitable limit shows that this value is necessarily zero. It follows that $\Lambda^+(\omega)$ and $\Lambda^-(\omega)$ are isotropic, and therefore each has dimension at most $k$.

    Since $\spectrum H_\omega\subseteq\Sigma$, the operator $H_\omega-\lambda$ has a bounded inverse (on $\ell^2(\bbZ,\bbC^k)$) for every $\omega$.
    Let $\psi$ be any solution of $H_\omega\psi=\lambda\psi$, and let $\psi^+$ coincide with $\psi$ at the sites $n\ge0$ and vanish at $n<0$.
    The sequence $f=(H_\omega-\lambda)\psi^+$ is supported on the sites $-1$ and $0$, so $\phi:=(H_\omega-\lambda)^{-1}f$ is square summable.
    Then $\psi^+-\phi$ is a solution that is square summable at $-\infty$, and $\psi-(\psi^+-\phi)$ is a solution that is square summable at $+\infty$.
    Thus, a dimension-counting argument shows that $\dim \Lambda^\pm(\omega) = k$ and $\cK\oplus\cK=\Lambda^-(\omega) \oplus \Lambda^+(\omega)$, so both data spaces are Lagrangian.

    The construction also gives the projection $P(\omega)$ onto $\Lambda^-(\omega)$ along $\Lambda^+(\omega)$: it maps the Cauchy data of $\psi$ to those of $\psi^+-\phi$.
    Since $H_{\omega}$ is strongly continuous in $\omega$ and  $\|(H_\omega-\lambda)^{-1}\| \leq [\operatorname{dist}(\lambda,\Sigma)]^{-1}$ for all $\omega$, the resolvent is strongly continuous as well. Therefore $P(\omega)$ is continuous in $\omega$, and so are its range $\Lambda^-(\omega)$ and its kernel $\Lambda^+(\omega)$.
\end{proof}

The next key fact that we will need is a suitable continuity argument. In fact, the proof provides another geometric interpretation of the Duistermaat index, showing that the  index provides  the integer correction needed to continuously choose an argument for the determinant of the unitary matrices associated to a continuously varying family of Lagrangian subspaces. More precisely, we have the following:

\begin{lemma} \label{lemma:F_continuous}
    Let $\mathcal{S}$ be the set of symplectic matrices $\tau$ satisfying $\tau\cG_0 = \cG_\infty$. For $\cL\in\Lagrangian(k,\bbC)$, put
    \begin{equation} \label{eq:g_def_F}
        g(\cL) := \frac1{2\pi}\sum_{j=1}^k\alpha_j,
    \end{equation}
where $e^{\iop \alpha_j}$ are the eigenvalues of $U(\cL)$ with $\alpha_j\in(-\pi,\pi]$ {\rm(}cf.\ Lemma~\ref{lemma:index_angles}{\rm)}. Then the function
    \begin{equation} \label{eq:F_def}
        F(\cL,\tau) := \Duistermaat(\cL,\cG_0,\cG_\infty) + g(\tau\cL) - g(\cL)
    \end{equation}
    is continuous on $\Lagrangian(k,\bbC)\times\mathcal{S}$.
\end{lemma}

The individual terms in \eqref{eq:F_def} are not continuous in general: the index may jump when $\cL$ meets $\cG_0$ or $\cG_\infty$, and $g$ jumps when its argument meets $\cG_\infty$. The content of Lemma~\ref{lemma:F_continuous} is that these jumps cancel. 

\begin{proof}[Proof of Lemma~\ref{lemma:F_continuous}]
    We first fix $\tau\in\mathcal{S}$ and show that $F(\cdot,\tau)$ is continuous along every smooth increasing path $\cL(t)$. The eigenvalues of $U(\cL(t))$ move counterclockwise as $t$ increases. When an angle $\alpha_j$ reaches $\pi$, it wraps around to $-\pi$. By \eqref{eq:cayley_Ginf}, the function $g(\cL(t))$ is therefore continuous from the left, and immediately after $t_0$ it jumps by $-\dim(\cL(t_0)\cap\cG_\infty)$. The path $\tau\cL(t)$ is also increasing, so $g(\tau\cL(t))$ is continuous from the left and jumps by
    \begin{equation} \label{eq:g_tau_jump}
        -\dim\big(\tau\cL(t_0)\cap\cG_\infty\big) = -\dim\big(\cL(t_0)\cap\cG_0\big).
    \end{equation}
    The index is continuous from the left by \cite[Theorem~3.2]{BerCoxLatSuk_jst26}, and it jumps by $\dim(\cL(t_0)\cap\cG_0)-\dim(\cL(t_0)\cap\cG_\infty)$ by Theorem~\ref{thm:BCLS_limits}. The three jumps cancel in \eqref{eq:F_def}.

    Next, we fix $\cL_0$ and show that $F(\cL_0,\cdot)$ is continuous. Notice that the only term that depends on $\tau$ is $g(\tau\cL_0)$. By \eqref{eq:cayley_Ginf}, the multiplicity of the eigenvalue $-1$ of $U(\tau\cL_0)$ is $\dim(\tau\cL_0\cap\cG_\infty)=\dim(\cL_0\cap\cG_0)$, which is the same for all $\tau\in\mathcal{S}$. Hence no angle reaches or leaves $\pi$, and $g(\tau\cL_0)$ is continuous in $\tau$.

    To prove joint continuity at $(\cL_0,\tau_0)$, let $\mathcal{B}$ be a contractible neighborhood of $\tau_0$ in $\symplectic(2k,\bbC)$, the group of $2k \times 2k$ symplectic matrices. Since this group is connected, there are maps 
    \[
    \eta_s: \mathcal{B} \to \symplectic(2k,\bbC),  \quad 0\le s\le1,
    \]
such that  $\eta_0(\tau)=\idty$ and $\eta_1(\tau)=\tau$ for all $\tau\in\mathcal{B}$ and $\eta_s(\tau)$ is a jointly continuous function of $(s,\tau) \in [0,1]\times \mathcal{B}$. The functions
    \begin{equation} \label{eq:f_homotopy}
        f_s(\cL,\tau) := \frac{\det U\big(\eta_s(\tau)\cL\big)}{\det U(\cL)}
    \end{equation}
    form a homotopy of maps from $\Lagrangian(k,\bbC)\times\mathcal{B}$ to the unit circle, and $f_0\equiv1$. By the homotopy lifting property \cite[Proposition~1.30]{Hatcher_AlgebraicTopology}, there exists a homotopy $\Theta_s$ of maps $\Lagrangian(k,\bbC)\times\mathcal{B}\to\bbR$ such that
    \begin{equation} \label{eq:Theta_s_lift}
        f_s(\cL,\tau) = e^{2\pi\iop\Theta_s(\cL,\tau)},
    \end{equation}
    and therefore the jointly continuous function $\Theta:=\Theta_1$ satisfies
    \begin{equation} \label{eq:Theta_def}
        e^{2\pi\iop\Theta(\cL,\tau)} = \frac{\det U(\tau\cL)}{\det U(\cL)} = e^{2\pi\iop F(\cL,\tau)}, \quad
        (\cL,\tau) \in \Lagrangian(k,\bbC) \times (\mathcal{B} \cap \mathcal{S}).
    \end{equation}
    The last equality holds by definition of $g$ and because $\Duistermaat(\cL,\cG_0, \cG_\infty)$ is an integer.

    Therefore $n:=F-\Theta$ is integer-valued, and it remains to show that $n$ is constant for $\tau$ close to $\tau_0$. Any $\cL_1,\cL_2\in\Lagrangian(k,\bbC)$ are connected by an increasing path by standard arguments (cf.\ \cite[Lemma~4.4]{BerCoxLatSuk_cmb26}). Along such a path, $n(\cdot,\tau)$ is continuous and integer-valued, hence constant. Thus $n(\cL,\tau)=n(\cL_0,\tau)$ for all $\cL$. Finally, $n(\cL_0,\tau)$ is continuous in $\tau$ and integer-valued, so it is constant for $\tau$ close to $\tau_0$. Thus, near $(\cL_0,\tau_0)$, $F$ coincides with a shift of the continuous function $\Theta$ by a constant integer and hence is itself continuous at $(\cL_0,\tau_0)$.
\end{proof}

\begin{lemma} \label{lemma:interpolation}
    Let $\lambda\in\bbR$, and let $\Lambda:\Omega\to\Lagrangian(k,\bbC)$ be continuous and satisfy $\tau_0(\omega,\lambda)\Lambda(\omega)=\Lambda(T\omega)$ for all $\omega\in\Omega$. Then 
\begin{equation}
    \int\! \Duistermaat(\Lambda(\omega), \cG_0, \cG_\infty) \, \rmd \mu(\omega) 
    \in \mathfrak{A}(\Omega,T,\mu).
\end{equation}
\end{lemma}

\begin{proof}
Following the notation of Lemma~\ref{lemma:F_continuous}, put
    \begin{equation} \label{eq:zeta_def_alt}
        \zeta(\omega) := \det U\big(\Lambda(\omega)\big) = e^{2\pi\iop g(\Lambda(\omega))}
    \end{equation}
    and
    \begin{equation} \label{eq:h_identity_alt}
        h(\omega) := F\big(\Lambda(\omega),\tau_0(\omega,\lambda)\big)
        = \Duistermaat\big(\Lambda(\omega),\cG_0,\cG_\infty\big) + g\big(\Lambda(T\omega)\big) - g\big(\Lambda(\omega)\big).
    \end{equation}
    The function $\zeta$ is continuous, and $h$ is continuous by Lemma~\ref{lemma:F_continuous}, since $\tau_0(\omega,\lambda)$ is symplectic, maps $\cG_0$ to $\cG_\infty$ and depends continuously on $\omega$.
    Since the index is an integer,
    \begin{equation} \label{eq:h_lift_alt}
        e^{2\pi\iop h(\omega)} = \frac{e^{2\pi\iop g(\Lambda(T\omega))}}{e^{2\pi\iop g(\Lambda(\omega))}} = \frac{\zeta(T\omega)}{\zeta(\omega)},
    \end{equation}
    so $\zeta$ and $h$ satisfy \eqref{eq:winding_pair}, and $\int_\Omega h\,\rmd\mu\in\mathfrak{A}(\Omega,T,\mu)$ by \eqref{eq:Schwartzman_def}. All terms in \eqref{eq:h_identity_alt} are bounded and measurable. Integrating both sides of \eqref{eq:h_identity_alt} and using $T$-invariance of $\mu$ yields
    \begin{equation} \label{eq:N_equals_winding_alt}
        \int_\Omega \! \Duistermaat\big(\Lambda(\omega),\cG_0,\cG_\infty\big)\,\rmd\mu(\omega) = \int_\Omega \! h\,\rmd\mu \in \mathfrak{A}(\Omega,T,\mu),
    \end{equation}
    as promised.
\end{proof}

\begin{proof}[Proof of Theorem~\ref{thm:gap_labelling}]
    Since $\lambda \in \bbR \setminus \Sigma$, Lemma~\ref{lemma:invariant_section} provides continuous maps
    \begin{equation} \label{eq:sections}
        \Lambda^\pm : \Omega \to \Lagrangian(k,\bbC)
 \text{ such that }
    \tau_0(\omega,\lambda) \Lambda^\pm(\omega)
    = \Lambda^\pm(T\omega).
\end{equation}
The maps $\Lambda^\pm$ satisfy other properties, but we will only need continuity and equivariance. 

    Fix $\omega_* \in \Omega$ satisfying \eqref{eq:IDS:weakConv} and such that the averages of $\Duistermaat(\Lambda^\pm(\cdot),\cG_0,\cG_\infty)$ along the orbit of $\omega_*$ converge to its integral with respect to $\mu$; by Birkhoff's ergodic theorem, $\mu$-almost every point has these properties. Consider $H = H_{\omega_*}$, and define
    \begin{equation} \label{eq:Mn_recursion}
        \cM_0:= \cG_\infty, \quad
        \cM_{n+1} = \tau_n \cM_{n},
    \end{equation}
    where $\tau_n := \tau_n(\omega_* , \lambda)$.
    In other words $\cM_n = \cM_{n-1,n}$ for the truncation of $H$ to a finite interval starting from zero. Fix $\sigma \in \{\pm\}$ and put $\Lambda_n:= \Lambda^\sigma(T^n\omega_*)$. The main idea is to compare $\cM_n$ to $\Lambda_n$.

By the cocycle identity \eqref{eq:DuisterCocycle}, symplectic invariance, and the helpful fact $\tau_n \cG_0 = \cG_\infty$, we have the following for all $N \in \bbN$: 
    \begin{align}
     \nonumber
   & \left| \sum_{n=1}^N \Duistermaat(\cM_n,\cG_0, \cG_\infty) - \sum_{n=1}^N \Duistermaat(\Lambda_n,\cG_0, \cG_\infty) 
        \right| \\
        & \qquad = 
         \left| \sum_{n=1}^N \Duistermaat(\cM_n,\Lambda_n, \cG_\infty) - \sum_{n=1}^N \Duistermaat(\cM_n,\Lambda_n, \cG_0)
        \right|  \nonumber \\
         & \qquad = 
         \left| \sum_{n=1}^N \Duistermaat(\cM_n,\Lambda_n, \cG_\infty) - \sum_{n=1}^N \Duistermaat(\cM_{n+1}, \Lambda_{n+1}, \cG_\infty)
        \right|  \nonumber \\
        & \qquad=\big| \Duistermaat(\cM_1,\Lambda_1, \cG_\infty) -  \Duistermaat(\cM_{N+1}, \Lambda_{N+1}, \cG_\infty)
        \big| \nonumber \\
        &\qquad \leq k,\label{eq:telescoping_bound}
    \end{align}
where the last estimate holds because $\Duistermaat$ takes values in $\{0,\ldots,k\}$.
    Consequently, by Theorem~\ref{thm:osc},
    \begin{equation} \label{eq:IDSbyDuiOfStable}
    n_-(H_{\omega_*,N} - \lambda)          
        = \sum_{n=1}^N \Duistermaat(\cM_n,\cG_0, \cG_\infty)
        = \sum_{n=1}^N \Duistermaat(\Lambda_n,\cG_0, \cG_\infty) + O(k) .
    \end{equation}
Dividing by $N$, sending $N\to \infty$, and using \eqref{eq:IDS:weakConv} and the choice of $\omega_*$, we see
\begin{equation} \label{eq:IDS_mean_index}
    k\mathcal{N}(\lambda) = \lim_{N \to \infty} \frac{1}{N}\sum_{n=1}^N \Duistermaat(\Lambda_n,\cG_0, \cG_\infty) 
    = \int_\Omega \! \Duistermaat(\Lambda^\sigma(\omega), \cG_0, \cG_\infty) \, \rmd \mu(\omega).
\end{equation}
    The right-hand side of \eqref{eq:IDS_mean_index} belongs to the Schwartzman group by  Lemma~\ref{lemma:interpolation}, while $k \mathcal{N}(\lambda)$ belongs to $[0,k]$ by definition.
\end{proof}

\bibliographystyle{siam}

\bibliography{treesbib,bk_bibl}

\end{document}